\documentclass[12pt,a4paper]{article}

\usepackage[a4paper,margin=2.45cm,headheight=15pt]{geometry}
\usepackage{amsmath,amssymb,amsthm,mathtools,bm}
\usepackage{booktabs,etoolbox}
\usepackage{graphicx,longtable,array,capt-of,float}
\usepackage{enumitem}
\usepackage{xcolor}
\usepackage{tikz}
\usepackage{hyperref}
\usepackage{fancyhdr}
\usepackage{microtype}

\hypersetup{
  colorlinks=true,
  linkcolor=blue!50!black,
  citecolor=green!35!black,
  urlcolor=blue!55!black,
  pdfauthor={Hebai Chen, Hongjin He, Man Jia},
  pdftitle={Three configurations of twenty-five limit cycles in cubic systems}
}

\setlist[itemize]{leftmargin=2.3em,itemsep=0.2em,topsep=0.3em}
\setlist[enumerate]{leftmargin=2.5em,itemsep=0.2em,topsep=0.3em}

\newtheorem{theorem}{Theorem}[section]
\newtheorem{proposition}[theorem]{Proposition}
\newtheorem{lemma}[theorem]{Lemma}
\newtheorem{corollary}[theorem]{Corollary}
\theoremstyle{definition}

\numberwithin{equation}{section}
\numberwithin{table}{section}
\numberwithin{figure}{section}
\allowdisplaybreaks[2]

\newcommand{\R}{\mathbb{R}}

\newcommand{\ann}[1]{\mathcal A_{#1}}

\title{\bfseries Three configurations of twenty-five\\limit cycles in cubic systems}
\author{
 	Hebai Chen\thanks{ School of Mathematics and Statistics,
 		HNP-LAMA, Central South University, Changsha, Hunan 410083, China.
 		Email: \texttt{chen\_hebai@csu.edu.cn}.}
 	\and
 	Hongjin He\thanks{ College of Mathematics and Statistics,
 		Key Laboratory of Nonlinear Analysis and its Applications
 		(Ministry of Education), Chongqing University,
 		Chongqing 401331, China.
 		Email: \texttt{hehongjin000@126.com}.}
 	\and
 	Man Jia\thanks{ School of Mathematics and Statistics,
 		Fuzhou University, Fuzhou, Fujian 350116, China.
 		Email: \texttt{manjia@fzu.edu.cn}.}
 }

 \date{}

\begin{document}
\maketitle

\begin{abstract}
\noindent
We raise the best known lower bound for the Hilbert number \(H(3)\) from 13 to 25. Our construction, based on the Melnikov method, yields three distinct configurations of twenty-five limit cycles in planar cubic polynomial systems.

\par\addvspace{1.1\baselineskip}
\noindent\textbf{Keywords.}\enspace Cubic polynomial systems, configurations of limit cycles, Hilbert 16th problem, Abelian integrals, Melnikov method.

\par\addvspace{0.55\baselineskip}
\noindent\textbf{2020 Mathematics Subject Classification.}\enspace Primary 34C07, Secondary 37G15.
\end{abstract}

\par\addvspace{0.8\baselineskip}
\pdfbookmark[1]{Contents}{papercontents}
\setcounter{tocdepth}{2}
\begingroup
\linespread{1}\fontsize{10.95}{12.8}\selectfont
\setlength{\parskip}{0pt}
\makeatletter
\patchcmd{\l@section}{\addvspace{1.0em \@plus\p@}}{\addvspace{.45em plus .1em}}{}{}
\makeatother
\tableofcontents
\endgroup
\clearpage

\section{Introduction}\label{sec:introduction}
In 1900, Hilbert presented a list of twenty-three mathematical
problems at the Second International Congress of Mathematicians
in Paris  \cite{Hilbert1902}.
The second part of his sixteenth problem concerns the number
and relative positions of limit cycles of planar polynomial
differential systems.
More precisely, consider the planar polynomial system
\begin{equation}\label{eq:intro-general-system}
	\dot{x}=P(x,y),\qquad
	\dot{y}=Q(x,y),\qquad
	\max\{\deg P,\deg Q\}\leq n,
\end{equation}
where $P,Q\in\mathbb{R}[x,y]$ and $n\geq 2$ is an integer.
Let $H(n)$ denote the exact upper bound on the number of limit
cycles among all systems of the form \eqref{eq:intro-general-system}.
The problem asks for the value of $H(n)$ and a description of
the possible relative positions of the limit cycles.

In 1923, Dulac claimed to have proved that every given planar
polynomial system has only finitely many limit cycles
\cite{Dulac1923}.
A gap was later found in his proof.
Subsequently, Ilyashenko and \'Ecalle independently published
lengthy works intended to address this gap and gave proofs of
the finiteness theorem \cite{Ilyashenko1991,Ecalle1992}.
The theorem states that each fixed planar polynomial system
has finitely many limit cycles; it does not imply that $H(n)$
is finite.
Smale noted that the works of Ilyashenko and \'Ecalle had
``yet to be thoroughly digested by the mathematical community'';
he also included a modern version of the second part of
Hilbert's sixteenth problem in his list of mathematical
problems for the twenty-first century and suggested that it was,
apart
from the Riemann hypothesis, the most elusive of Hilbert's
problems \cite{Smale1998}.
Yeung \cite{Yeung2025} more explicitly pointed out that both
papers intended to remedy the gap contain flaws, and constructed
a counterexample to Ilyashenko's work.
Recently, a preprint released by OpenAI claimed that, for each
fixed degree $n$, the number of limit cycles of a planar
polynomial system of degree at most $n$ admits a finite upper
bound depending only on $n$ \cite{OpenAI2026}.
The proof in the preprint remains to be independently verified.

For quadratic systems, Bautin proved that, under sufficiently
small quadratic polynomial perturbations, at most three limit
cycles can bifurcate in a sufficiently small neighborhood of
a nondegenerate center or weak focus \cite{Bautin1952}.
Subsequently, Petrovskii and Landis claimed to have proved
that $H(2)=3$ \cite{PetrovskiiLandis1955}, but a gap was later
found in their proof.
Shi and, independently, Chen and Wang
constructed quadratic
systems with four limit cycles \cite{ChenWang1979,Shi1980},
thereby establishing
\[
H(2)\geq 4.
\]
Gaiko proposed the conjecture that $H(2)=4$ \cite{Gaiko2006}.
However, whether $H(2)=4$ remains open, and a complete
classification of the relative positions of limit cycles
in quadratic systems is still unavailable; see
\cite{Zegeling2024,ArtesChenFerrerJia2025} and references therein.

For cubic systems, Sibirskii studied a class of cubic systems
without quadratic terms and proved that, under sufficiently
small parameter perturbations within this class, at most five
limit cycles can bifurcate in a sufficiently small neighborhood
of a nondegenerate center or weak focus. Moreover, this upper
bound can be attained \cite{Sibirskii1965}. Subsequently,
\.Zo{\l}adek further studied this result and provided
a proof \cite{Zoladek1994}.
In 1987, Li and Huang constructed a cubic system with eleven
limit cycles, establishing $H(3)\geq 11$
\cite{LiHuang1987}. Subsequently, Yu and Han, and Liu and
Huang constructed cubic systems with twelve small-amplitude
limit cycles, respectively \cite{YuHan2004,LiuHuang2005},
yielding $H(3)\geq 12$. In 2009, Li, Liu and Yang constructed
a cubic system with at least thirteen limit cycles by studying
the zeros of Abelian integrals associated with a near-Hamiltonian
system \cite{LiLiuYang2009}, thereby establishing
\[
H(3)\geq 13.
\]
In 2014, Liu and Li also constructed at least thirteen limit
cycles in a class of $Z_2$-equivariant cubic systems
\cite{LiuLi2014}.
Concerning the bifurcation of small-amplitude limit cycles
near a single singular point, Yu and Tian gave a construction
of a cubic system for which twelve small-amplitude limit cycles
can appear near a single singular point under perturbation.
The proof was subsequently completed by Gin\'e, Gouveia
and Torregrosa
\cite{YuTian2014,GineGouveiaTorregrosa2021}.
Later, Torregrosa constructed two new one-parameter families
of cubic systems and showed that, for particular parameter
values and under suitable cubic polynomial perturbations,
twelve small-amplitude limit cycles can bifurcate near a
single singular point in each family \cite{Torregrosa2025}.

For systems of higher degree, Christopher constructed a quartic
system for which seventeen small-amplitude limit cycles can
bifurcate from a nondegenerate center under quartic polynomial
perturbations \cite{Christopher2005}. Concerning lower bounds
for the total number of limit cycles, Johnson constructed a
quartic system with at least twenty-six limit cycles, thereby
obtaining $H(4)\geq 26$ \cite{Johnson2011}.
Han and Li obtained lower bounds for the number of limit cycles
of polynomial systems of several higher degrees, including
\cite{HanLi2012}
\[
H(11)\geq 153,\qquad H(12)\geq 157.
\]
Subsequently, Prohens and Torregrosa obtained the following
lower bounds by means of simultaneous degenerate Hopf
bifurcations from multiple reversible centers
\cite{ProhensTorregrosa2019}:
\[
\begin{gathered}
	H(4)\geq 28,\qquad H(5)\geq 37,\qquad
	H(6)\geq 53,\qquad H(7)\geq 74,\\
	H(8)\geq 96,\qquad H(9)\geq 120,\qquad
	H(10)\geq 142.
\end{gathered}
\]

For general degree $n$, Christopher and Lloyd constructed
polynomial systems and obtained an asymptotic lower bound
of order $n^2\ln n$ \cite{ChristopherLloyd1995}.
Subsequently, Han and Li further improved the lower bounds
for the Hilbert numbers and obtained \cite{HanLi2012}
\[
\liminf_{n\to\infty}
\frac{H(n)}{(n+2)^2\ln(n+2)}
\geq \frac{1}{2\ln 2}.
\]

Concerning the relationship between Hilbert numbers of
different degrees, Gasull and Santana proved that
\cite{GasullSantana2025}
\[
H(n+1)\geq H(n)+1,\qquad n\geq 2.
\]
In particular, if $H(n)<+\infty$, then $H(n+1)>H(n)$.

The aim of this paper is to obtain a lower bound for the Hilbert number $H(3)$ by studying limit cycle bifurcations in cubic near-Hamiltonian systems. We are also interested in the relative positions of the limit cycles. To state our main result, we first introduce some notation.

Two finite families of limit cycles have the same configuration if a plane homeomorphism takes one union onto the other~\cite{llibreRodriguez2004}. A selected cycle is innermost if its interior contains no other selected cycle. Let $\mathcal I(\gamma)$ be the set of innermost cycles in the closed disk bounded by $\gamma$. Two cycles $\gamma_1$ and $\gamma_2$ belong to the same \emph{nest} if and only if $\mathcal I(\gamma_1)=\mathcal I(\gamma_2)$.

We adapt the notation of Li and Huang~\cite{LiHuang1987} to record only the nesting of the cycles. Write $C$ for one limit cycle and $C^k$ for a nest of $k$ cycles. In $C^k\supset A$, the innermost member of the nest surrounds all cycles of $A$. We denote the union of two mutually exterior families $A,B$ by $A+B$ and the sum of $r$ copies of $A$ by $rA$. Thus $2C$ denotes two mutually exterior cycles and $C^2$ two nested cycles.

Our main result is as follows.
\begin{theorem}\label{thm:main}
For each of the following configurations, there exists a planar cubic polynomial differential system having at least twenty-five limit cycles, twenty-five of which form the prescribed configuration.
\begin{equation}\label{eq:configurations}
\begin{array}{ll}
 \textup{(a)} & C^{11}\supset [C^8+(C^4\supset 2C)],\\[2pt]
 \textup{(b)} & C^{11}\supset [C^7+(C^5\supset 2C)],\\[2pt]
 \textup{(c)} & C^{10}\supset [C^8+(C^5\supset 2C)].
\end{array}
\end{equation}
Consequently, $H(3)\geq 25$.
\end{theorem}

\begin{center}
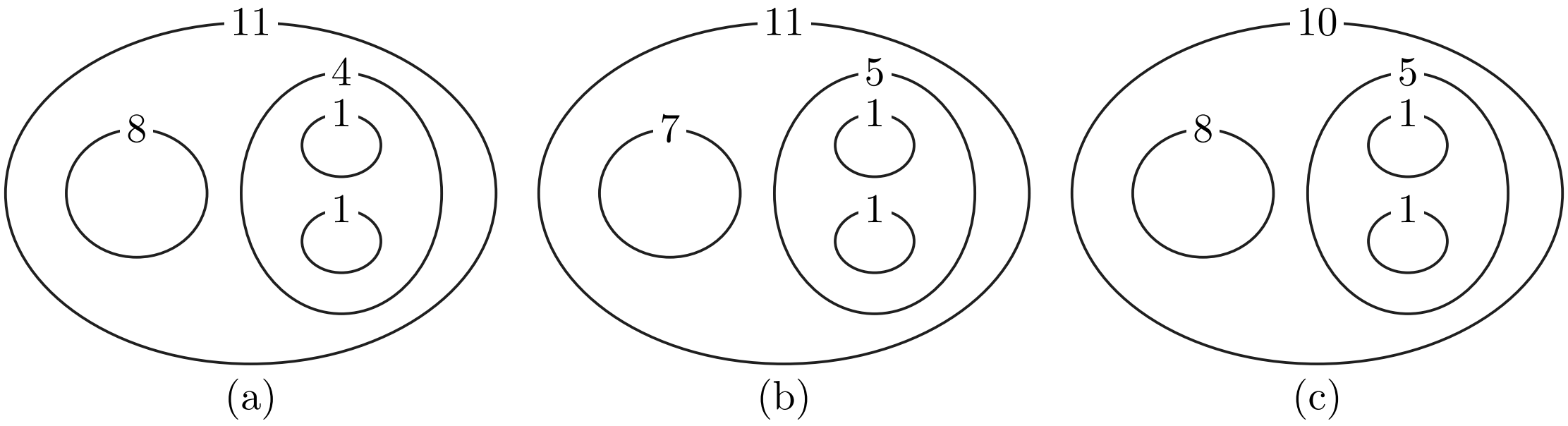
\begin{minipage}{\linewidth}\centering
\begingroup
\newcommand{\nestloop}[5]{%
  \draw[nest curve] (#1,#2) ellipse [x radius=#3cm,y radius=#4cm];
  \node[cycle count] at (#1,{#2+#4}) {#5};%
}
\begin{tikzpicture}[x=1cm,y=1cm,
  nest curve/.style={draw=black!88,line width=.72pt},
  cycle count/.style={font=\small,fill=white,inner xsep=1.6pt,inner ysep=0pt,
    text height=1.42ex,text depth=.13ex,outer sep=0pt},
  panel label/.style={font=\small,inner sep=0pt}]
\foreach \shiftx/\letter/\iindex/\jindex/\kindex in {0/a/8/11/4,5/b/7/11/5,10/c/8/10/5}{
 \begin{scope}[shift={(\shiftx,0)}]
   \nestloop{0}{0}{2.30}{1.60}{\jindex}
   \nestloop{-1.07}{0}{.66}{.60}{\iindex}
   \nestloop{.85}{0}{.94}{1.13}{\kindex}
   \nestloop{.85}{.45}{.37}{.295}{1}
   \nestloop{.85}{-.45}{.37}{.295}{1}
   \node[panel label] at (0,-1.93) {(\letter)};
 \end{scope}
}
\end{tikzpicture}
\endgroup\par
\captionof{figure}{The three configurations in~\eqref{eq:configurations}. Following Cima and Llibre~\cite[Fig.~3.1]{cimaLlibre1989}, we draw one curve per nest. Its label $k$ represents $k$ parallel copies in a thin annular neighborhood.}\label{fig:cycleDistributions}
\end{minipage}\end{center}

The paper is organized as follows. In Section~\ref{sec:geometry},
we study the phase portrait of the unperturbed cubic Hamiltonian
system and construct its cubic perturbation. In
Section~\ref{sec:melnikov}, we calculate the first and second
Melnikov functions and study their asymptotic expansions near
the centers, at infinity and near the double homoclinic loop.
In particular, we establish a relation among the asymptotic
expansions of the second Melnikov functions on the three
period annuli adjacent to the double homoclinic loop.
Using these results, in Section~\ref{sec:zeros} we first
give sufficient conditions for the simultaneous bifurcation
of limit cycles from several period annuli and then apply
them to prove Theorem~\ref{thm:main}.

\clearpage
\section[The unperturbed Hamiltonian system and its perturbation]{The unperturbed Hamiltonian system\\and its perturbation}\label{sec:geometry}
In this section we first determine the types of the equilibria and the nine period annuli of the Hamiltonian system under consideration. We then construct a cubic perturbation of this system.

Consider the Hamiltonian system
\begin{equation}\label{eq:H}
\begin{cases}
\dot x=-\partial_y H=C(x)y-y^3,\\
\dot y=\partial_x H=F'(x)-\dfrac{C'(x)y^2}{2}
\end{cases}
\end{equation}
or the foliation in $\mathbb{R}^2$ determined by $dH=0$ with the Hamiltonian function
\begin{equation*}
H(x,y)=F(x)+\tfrac14y^4-\tfrac12 C(x)y^2=V(x)+\tfrac14\bigl(y^2-C(x)\bigr)^2,
\end{equation*}
where
\begin{equation*}
C(x)=\alpha_0+\alpha_1x+\alpha_2x^2,\quad F(x)=\tfrac14 x^4+\tfrac{1-b}{3}x^3-\tfrac b2x^2,\quad V(x)=F(x)-\tfrac14 C(x)^2.
\end{equation*}
We suppose that the Hamiltonian system~\eqref{eq:H} satisfies the following conditions.
\begin{itemize}
\item $b>0$, $\alpha_0>0$, $\alpha_2<1$, $C(-1)>0$ and $C(b)>0$,
\item $V'(x)$ has three real roots $\xi_1<\xi_2<\xi_3$ with $C(\xi_j)>0$, $j=1,2,3$.
\end{itemize}
By some standard arguments in the theory of ordinary differential equations (see, for instance, \cite{DLA2006}), the following results can be established.
\begin{itemize}
\item[(i)] Since $F'(x)=x(x+1)(x-b)$, a direct calculation shows that system~\eqref{eq:H} has the following nine non-degenerate equilibria.
\begin{itemize}
\item three axial points $(a,0)$, $a=-1,0,b$,
\item three pairs of points $(\xi_j,\pm\sqrt{C(\xi_j)})$, $j=1,2,3$.
\end{itemize}
\item[(ii)] These nine equilibria consist of five centers and four saddles. It is clear that a non-degenerate equilibrium of a Hamiltonian system in $\mathbb{R}^2$ is either a center or a saddle. Denote the number of centers and saddles by $n_c$ and $n_s$ respectively. Then we have
    $$
    n_c+n_s=9.
    $$
    On the other hand, system \eqref{eq:H} has no equilibria at infinity since the leading homogeneous part of the Hamiltonian $H(x,y)$
    \begin{equation*}
    H_4(x,y)=\frac{1}{4} x^4+\frac{1}{4} y^4-\frac{1}{2} \alpha_2 x^2y^2,\ \alpha_2<1,
    \end{equation*}
    has no real linear factors. Note that the indices of a center and a saddle in a smooth vector field are $+1$ and $-1$ respectively. Using the Poincar\'e--Hopf theorem for the compactified system on the Poincar\'e sphere $\mathbb{S}^2$, we have
    $$
    2=\chi(\mathbb{S}^2)=2(n_c-n_s),
    $$
    i.e. $n_c-n_s=1$. It follows that $n_c=5,n_s=4$, i.e. system \eqref{eq:H} has five centers and four saddles.
\item[(iii)] The Hessian determinants of the Hamiltonian $H$ at the three axial equilibria are
\[
 \det\operatorname{Hess}H(a,0)=-C(a)F''(a),\qquad a=-1,0,b.
\]
Since $F''(-1)=1+b$, $F''(0)=-b$ and $F''(b)=b(b+1)$, it follows from $C(-1)>0$, $C(0)>0$ and $C(b)>0$ that $(-1,0)$ and $(b,0)$ are saddles and $(0,0)$ is a center.

On the other hand, the Hessian determinants of $H$ at the other six equilibria are
\[
 \det\operatorname{Hess}H(\xi_j,\pm\sqrt{C(\xi_j)})
 =2C(\xi_j)V''(\xi_j),\qquad j=1,2,3.
\]
Since $\xi_1,\xi_2,\xi_3$ are three consecutive simple zeros of $V'(x)$, $V''(\xi_1)$ and $V''(\xi_3)$ have the same sign, which is opposite to that of $V''(\xi_2)$. Hence the four equilibria corresponding to $j=1,3$ are of the same type and the remaining two are of the other type. By \textup{(ii)}, exactly four of these six equilibria are centers. Thus the former four are centers and the latter two are saddles.
\end{itemize}
We refer to this configuration of equilibria as Case~\textup{(A)} and label the equilibria as follows.
\begin{itemize}
\item The five centers are $O_0=(0,0)$,
$O_1=(\xi_1,\sqrt{C(\xi_1)})$, $O_2=(\xi_1,-\sqrt{C(\xi_1)})$,
$O_3=(\xi_3,\sqrt{C(\xi_3)})$ and $O_4=(\xi_3,-\sqrt{C(\xi_3)})$.
\item The four saddles are $S_1=(-1,0)$, $S_2=(b,0)$,
$S_3=(\xi_2,\sqrt{C(\xi_2)})$ and $S_4=(\xi_2,-\sqrt{C(\xi_2)})$.
\end{itemize}

\begin{figure}[H]
\centering
\includegraphics[width=.90\linewidth]{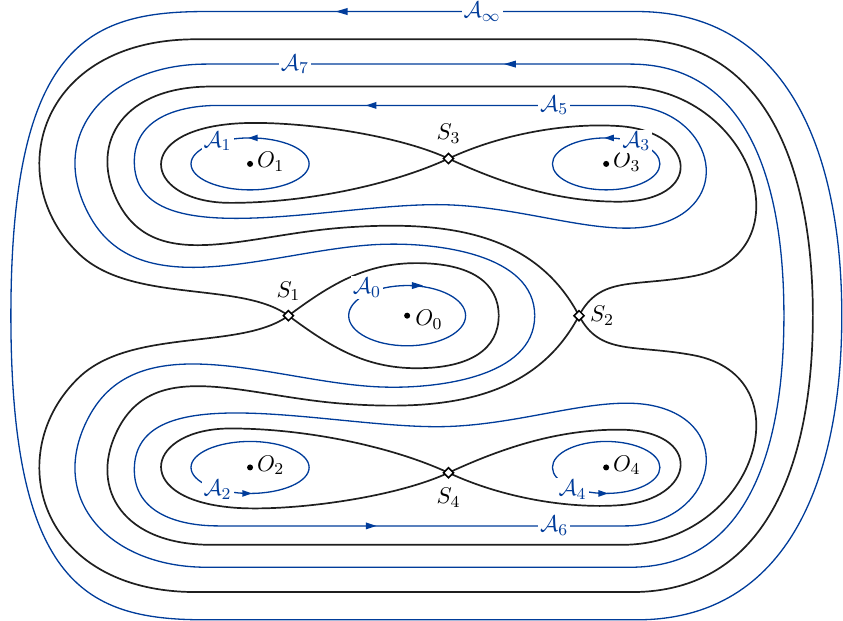}
\caption{The nine period annuli of system~\eqref{eq:H}. Dots and diamonds denote centers and saddles, respectively. The black curves are separatrices. The oriented curves represent periodic orbits.}
\label{fig:phase}
\end{figure}

We shall consider the following subcase of Case~\textup{(A)}. Assume further that $0<\alpha_2<1$ and $C(x)>0$ for all $x\in\R$. Put
\[
 e_j=V(\xi_j)\quad (j=1,2,3),\qquad R=F(b)=H(S_2),\qquad L=F(-1)=H(S_1).
\]
Assume that the six distinct critical values of $H$ satisfy
\begin{equation}\label{eq:order}
 e_1<e_3<e_2<R<L<H(O_0)=0.
\end{equation}
Under the ordering~\eqref{eq:order}, system~\eqref{eq:H} has nine period annuli, as shown in Figure~\ref{fig:phase}. Following \cite{LiLiuYang2009}, we describe each maximal period annulus by its energy interval and the centers enclosed by its ovals. See Table~\ref{tab:annuli}.

More specifically, for $j=0,\ldots,4$, the closed orbits in $\ann{j}$ surround $O_j$ alone. In $\ann{5}$, each orbit surrounds $O_1,O_3$ and the saddle $S_3$. In $\ann{6}$, each orbit surrounds $O_2,O_4$ and the saddle $S_4$. In $\ann{7}$, each orbit surrounds the four off-axis centers $O_1,O_2,O_3,O_4$ and the three saddles $S_2$, $S_3$, and $S_4$. The closed orbits in the exterior annulus $\ann{\infty}$ surround all nine equilibria.

To see this, write the level curves of $H$ in the form
\begin{equation}\label{eq:branches}
 y^2=C(x)\pm2\sqrt{h-V(x)}.
\end{equation}
For $V(x)\le h$ the plus sign gives a positive value of $y^2$, whereas the minus sign is admissible precisely when $F(x)\ge h$. Below $R$ we have $F(x)>h$ for every $x$. Thus each interval of $\{V\le h\}$ gives one oval in each half-plane at regular levels. The two intervals coalesce at $e_2$, where an eight-loop occurs in each half-plane. This accounts for $\ann{1},\ldots,\ann{6}$.

For $h>e_2$, the set $\{V\le h\}$ is a single interval. The two branches in~\eqref{eq:branches} meet at its endpoints, and the upper and lower halves of the minus branch meet at the roots of $F(x)=h$. At $h=R$ the two limiting loops form an eight-loop through $S_2$. For $R<h<L$ the equation $F(x)=h$ has two roots, both positive, and the four arcs form one oval. For $L<h<0$ there are four roots. The two middle roots bound the projection of the oval about $O_0$, and the two extreme roots lie on the exterior oval. At $h=L$ the two limiting homoclinic loops meet at $S_1$. The central oval shrinks to $O_0$ as $h\to0^-$, while the exterior oval remains regular and continues to infinity. These are all the possible branches of~\eqref{eq:branches}.

\begin{table}[H]\centering\small
\caption{The nine maximal period annuli of~\eqref{eq:H}.}
\label{tab:annuli}
\begin{tabular}{@{}lll@{}}\toprule
Annulus & Centers enclosed by one oval & Energy interval\\\midrule
$\ann{0}$ & $O_0$ & $(L,0)$\\
$\ann{1},\ann{2}$ & $O_1$, $O_2$, respectively & $(e_1,e_2)$\\
$\ann{3},\ann{4}$ & $O_3$, $O_4$, respectively & $(e_3,e_2)$\\
$\ann{5}$ & $O_1,O_3$ & $(e_2,R)$\\
$\ann{6}$ & $O_2,O_4$ & $(e_2,R)$\\
$\ann{7}$ & $O_1,O_2,O_3,O_4$ & $(R,L)$\\
$\ann{\infty}$ & $O_0,O_1,O_2,O_3,O_4$ & $(L,+\infty)$\\\bottomrule
\end{tabular}
\end{table}

We now construct the perturbation. Let $d(x)=d_0+d_1x+d_2x^2$ and $g(x)=g_0+g_1x+g_2x^2$. For $c$ such that $V'(c)\ne0$, set
\begin{equation}\label{eq:A}
 \kappa=-g(c)/V'(c).
\end{equation}
By~\eqref{eq:A}, $g(c)+\kappa V'(c)=0$, so there is a polynomial $A(x)$ satisfying
\begin{equation}\label{eq:division}
 (x-c)A(x)=g(x)+\kappa V'(x).
\end{equation}
Consider the cubic perturbation of~\eqref{eq:H} given by
\begin{equation}\label{eq:system}
 \begin{cases}
 \dot x=C(x)y-y^3-\varepsilon A(x),\\[2pt]
 \dot y=F'(x)-\tfrac12 C'(x)y^2+\varepsilon\bigl(yA'(x)+\tfrac12(x-c)y^2\bigr)\\
 \hspace{3em}{}+\varepsilon^2\bigl([d(x)+\tfrac{\kappa}{2}C'(x)]y+\tfrac{d_3}{3}y^3\bigr).
 \end{cases}
\end{equation}
Equivalently, the perturbed foliation is given by
\begin{equation}\label{eq:foliation}
 dH+\varepsilon\omega_1+\varepsilon^2\omega_2=0,
\end{equation}
where
\[
 \omega_1=d(yA(x))+\tfrac12(x-c)y^2dx,\qquad
 \omega_2=\left((d(x)+\tfrac{\kappa}{2}C'(x))y+\tfrac{d_3}{3}y^3\right)dx.
\]
We denote by $\lambda=(b,\alpha_0,\alpha_1,\alpha_2,d_0,d_1,d_2,d_3,g_0,g_1,g_2)$ the vector of parameters other than $c$.

To prove Theorem~\ref{thm:main}, we shall fix $c$ and all the components of $\lambda$ except $d_0$ and $d_1$. For each configuration in~\eqref{eq:configurations} we shall then choose a pair $(d_0,d_1)$ such that the corresponding system~\eqref{eq:system} realizes this configuration for all sufficiently small nonzero $\varepsilon$.

\section[Melnikov functions and their asymptotic expansions]{Melnikov functions and their\\asymptotic expansions}\label{sec:melnikov}
In this section we first give formulas for the first and second Melnikov functions of system~\eqref{eq:system}. We then study their asymptotic behavior near the centers, at infinity and near the saddle connections of the unperturbed system~\eqref{eq:H}.

\subsection{General formulas for the Melnikov functions}\label{sec:general}
In this subsection we calculate the first Melnikov function on each period annulus and the second Melnikov function on the period annuli symmetric about the $x$-axis.

Fix a period annulus $\mathcal A=\ann{j}$ from Section~\ref{sec:geometry}. Let $\Gamma_h^{\mathcal A}$ be the oval of the level set $H(x,y)=h$ in $\mathcal A$, oriented by the Hamiltonian flow, and let $T^{\mathcal A}(h)$ denote its period. On a transversal parametrized by $h$, let $\Pi^{\mathcal A}(h,\varepsilon)$ denote the Poincar\'e first return map of system~\eqref{eq:system}. The corresponding displacement function is defined by
\[
 \Delta^{\mathcal A}(h,\varepsilon)=\Pi^{\mathcal A}(h,\varepsilon)-h.
\]
If the displacement function does not vanish identically, then on every compact subinterval of the energy interval of $\mathcal A$ it has the expansion
\[
 \Delta^{\mathcal A}(h,\varepsilon)=\varepsilon^k M_k^{\mathcal A}(h)+O(\varepsilon^{k+1}),\quad M_k^{\mathcal A}(h)\not\equiv 0,
\]
where the first non-zero coefficient $M_k^{\mathcal A}(h)$ is called the $k$th Melnikov function. The classical Poincar\'e--Pontryagin--Melnikov theorem~\cite{li2004,francoise1996} relates the limit cycles that bifurcate under perturbation to the zeros of the Melnikov function.

\begin{lemma}[Poincar\'e--Pontryagin--Melnikov]\label{lem:persistence}
Let $\mathcal A$ be a period annulus with energy interval $J$, and let
$M_k^{\mathcal A}$ be the first non-vanishing Melnikov function on $J$.
If a limit cycle bifurcates from the periodic orbit $\Gamma_{h_0}^{\mathcal A}$
with $h_0\in J$, then $M_k^{\mathcal A}(h_0)=0$.
If $h_0$ is a simple zero of $M_k^{\mathcal A}$, then exactly one limit
cycle bifurcates from $\Gamma_{h_0}^{\mathcal A}$, and it is hyperbolic.

More generally, if $a<b$ lie in $J$ and
$M_k^{\mathcal A}(a)M_k^{\mathcal A}(b)<0$, then for all sufficiently
small $\varepsilon\ne0$ the perturbed system has at least one limit cycle
in the annulus bounded by $\Gamma_a^{\mathcal A}$ and $\Gamma_b^{\mathcal A}$.
\end{lemma}

Let $D_h^{\mathcal A}$ be the bounded domain enclosed by
$\Gamma_h^{\mathcal A}$. For nonnegative integers $p$ and $\ell$, put
\[
 I_{p\ell}^{\mathcal A}(h)=\iint_{D_h^{\mathcal A}}x^py^\ell\,dx\,dy.
\]
We write $\sigma_{\mathcal A}=1$ if the Hamiltonian flow traverses
$\Gamma_h^{\mathcal A}$ counterclockwise and $\sigma_{\mathcal A}=-1$
otherwise. The ovals in $\ann{0}$ are oriented clockwise
since $H$ has a local maximum at $O_0$. For $\ann{1},\ldots,\ann{6}$, we have
$h<R$ and, by~\eqref{eq:branches}, $H<h$ between the two branches
of each oval in the same half-plane. Hence these ovals are oriented
counterclockwise. The same is true for $\ann{7}$ and $\ann{\infty}$,
since the flow points upwards at the rightmost intersection with
the $x$-axis, where $\dot y=F'(x)>0$.

We shall use Fran\c coise's recursive algorithm~\cite{francoise1996,li2004}
to calculate the Melnikov functions of system~\eqref{eq:system}
and express them in terms of the above double integrals.

\begin{proposition}\label{prop:melnikov}
On any period annulus $\mathcal A$, the first Melnikov function is
\begin{equation}\label{eq:M1}
 M_1^{\mathcal A}(h)=\sigma_{\mathcal A}
   \bigl(I_{11}^{\mathcal A}(h)-cI_{01}^{\mathcal A}(h)\bigr).
\end{equation}
If the ovals of $\mathcal A$ are invariant under the reflection
$\mathcal R(x,y)=(x,-y)$, then $M_1^{\mathcal A}\equiv0$ and
\begin{equation}\label{eq:M2}
 M_2^{\mathcal A}(h)=\sigma_{\mathcal A}\left(
 \sum_{p=0}^{2}d_p I_{p0}^{\mathcal A}(h)+d_3I_{02}^{\mathcal A}(h)
 -\sum_{p=0}^{2}g_p\frac{d}{dh}I_{p2}^{\mathcal A}(h)\right).
\end{equation}
\end{proposition}
\begin{proof}
Since the integral of $d(yA)$ along a closed oval vanishes, it follows
from~\eqref{eq:foliation} and Green's formula that
\[
 \begin{aligned}
 M_1^{\mathcal A}(h)
 &=-\oint_{\Gamma_h^{\mathcal A}}\omega_1
 =-\tfrac12\oint_{\Gamma_h^{\mathcal A}}(x-c)y^2\,dx\\
 &=\sigma_{\mathcal A}\iint_{D_h^{\mathcal A}}(x-c)y\,dx\,dy.
 \end{aligned}
\]
This gives~\eqref{eq:M1}. If $\Gamma_h^{\mathcal A}$ is symmetric
about the $x$-axis, then so is $D_h^{\mathcal A}$. Hence both
$I_{11}^{\mathcal A}(h)$ and $I_{01}^{\mathcal A}(h)$ vanish.

We now calculate the second Melnikov function on each of these
symmetric period annuli. By Fran\c coise's algorithm, the second Melnikov function has the form
$$
M_2^{\mathcal A}=-\oint_{\Gamma_h^{\mathcal A}}(\chi\omega_1+\omega_2),
$$
where the analytic functions $\chi$ and $S$ satisfy the cohomological equation
$$
\omega_1=d(yA)+\tfrac12(x-c)y^2dx=-\chi dH + dS.
$$
For the existence and analyticity of $\chi$ and $S$ in a neighborhood of each oval,
see \cite{gavrilov2005}.

Taking the exterior derivative, we have
$$
-d\chi\wedge dH=X_H\chi dx\wedge dy=-(x-c)y dx\wedge dy,
$$
i.e.
\begin{equation}\label{eq:eq0}
\frac{d}{dt}\chi(x(t),y(t))=X_H\chi=-(x-c)y,
\end{equation}
where $X_H=(-\partial_y H,\partial_x H)$. Then we have
\[
X_H(\chi\circ\mathcal R)=-(X_H\chi)\circ\mathcal R=X_H\chi,
\]
which means $\chi\circ\mathcal R-\chi$ is constant on each symmetric oval.
It vanishes where the oval meets the $x$-axis, so $\chi(x,-y)=\chi(x,y)$
on the oval. Since $\mathcal R$ reverses the orientation of the
oval and leaves $\chi(x,y)(x-c)y^2\,dx$ invariant, we obtain
\begin{equation}\label{eq:eq1}
\tfrac12\oint_{\Gamma_h^{\mathcal A}}\chi(x-c)y^2dx=0.
\end{equation}

The unperturbed Hamiltonian system \eqref{eq:H} gives
\[
\dot x=-y\bigl(y^2-C(x)\bigr),\qquad
\dot y=V'(x)-\tfrac12 C'(x)\bigl(y^2-C(x)\bigr).
\]
Multiplying the second equation by $y^2$ and using the first equation, we obtain
\[
d(\frac{y^3}{3})
=V'(x)y^2dt+\tfrac12 C'(x)ydx.
\]
Integrating over one period of $\Gamma_h^{\mathcal A}$, we find
\begin{equation}\label{eq:eq2}
\int_0^{T^{\mathcal A}(h)} V'(x)y^2\,dt
=-\frac12\oint_{\Gamma_h^{\mathcal A}} C'(x)ydx.
\end{equation}

We can now calculate the two integrals in Fran\c coise's formula.
Integrating by parts and using~\eqref{eq:eq0}, \eqref{eq:eq1}
and~\eqref{eq:division}, we obtain
\[
 \begin{aligned}
 \oint_{\Gamma_h^{\mathcal A}}\chi\omega_1
 &=\oint_{\Gamma_h^{\mathcal A}}\chi\,d(yA)
 =-\oint_{\Gamma_h^{\mathcal A}}yA(x)\,d\chi\\
 &=\int_0^{T^{\mathcal A}(h)}(x-c)A(x)y^2\,dt\\
 &=\int_0^{T^{\mathcal A}(h)}g(x)y^2\,dt
   -\frac{\kappa}{2}\oint_{\Gamma_h^{\mathcal A}}C'(x)y\,dx,
 \end{aligned}
\]
where the last equality follows from~\eqref{eq:eq2}. On the other hand,
\[
 \oint_{\Gamma_h^{\mathcal A}}\omega_2
 =\oint_{\Gamma_h^{\mathcal A}}\left(d(x)y+\tfrac{d_3}{3}y^3\right)dx
   +\frac{\kappa}{2}\oint_{\Gamma_h^{\mathcal A}}C'(x)y\,dx.
\]
Adding these two equalities, we see that the terms containing
$\kappa$ cancel. Applying Green's formula to the remaining integral
with respect to $x$, we get
\[
 M_2^{\mathcal A}(h)
 =\sigma_{\mathcal A}\iint_{D_h^{\mathcal A}}
       \bigl(d(x)+d_3y^2\bigr)\,dx\,dy
  -\int_0^{T^{\mathcal A}(h)}g(x)y^2\,dt.
\]

Let $dl$ denote the arc length element along
$\Gamma_h^{\mathcal A}$. Since
$dl=\sqrt{\dot x^2+\dot y^2}\,dt=|\nabla H|\,dt$,
it follows from the coarea formula (see, for instance,
\cite[Appendix~C.3, Theorem~5]{evans2010}) that,
for any polynomial $f(x,y)$,
\begin{equation}\label{eq:periods}
 \begin{aligned}
 \frac{d}{dh}\iint_{D_h^{\mathcal A}}f(x,y)\,dx\,dy
 &=\sigma_{\mathcal A}\oint_{\Gamma_h^{\mathcal A}}
       \frac{f(x,y)}{|\nabla H|}\,dl\\
 &=\sigma_{\mathcal A}\int_0^{T^{\mathcal A}(h)}
       f(x(t),y(t))\,dt.
 \end{aligned}
\end{equation}

Taking $f(x,y)=g(x)y^2$, we obtain
\[
 \int_0^{T^{\mathcal A}(h)}g(x)y^2\,dt
 =\sigma_{\mathcal A}\sum_{p=0}^{2}g_p\frac{d}{dh}I_{p2}^{\mathcal A}(h).
\]
Substitution gives~\eqref{eq:M2}.
\end{proof}

It follows from~\eqref{eq:M2} that, for fixed $\lambda$,
$M_2^{\mathcal A}$ is independent of $c$. Thus we can choose $c$
in~\eqref{eq:M1} without changing the zeros of the second Melnikov
functions. We shall use this fact in the proof of
Corollary~\ref{cor:global}.

\subsection{Asymptotic expansions of Abelian integrals}\label{sec:moments}
By Proposition~\ref{prop:melnikov}, it suffices to study the double
integrals $I_{p\ell}^{\mathcal A}(h)$ and their derivatives.
Near a center and at infinity, a suitable change of scale transforms
the boundary of the domain of integration into an oval close to a
fixed homogeneous level curve. The following proposition gives the
coefficients of the resulting expansions as integrals over a fixed
domain.

\begin{proposition}\label{prop:moments}
Let $K$ be a positive definite homogeneous polynomial of degree $m\ge2$, and let $P$ and $Q$ be homogeneous polynomials of degrees $m+\delta$ and $m+2\delta$, respectively, where $\delta=1$ or $-1$. Denote by $D(\rho)$ the domain bounded by the oval of
\[
 K(X,Y)+\rho P(X,Y)+\rho^2 Q(X,Y)=1
\]
which tends to the oval $K=1$ as $\rho\to0$. For a homogeneous polynomial $R$ of degree $k$, the integral $I_R(\rho)=\iint_{D(\rho)}R\,dX\,dY$ is real analytic at $\rho=0$ and
\begin{equation}\label{eq:moments}
\begin{aligned}
 I_R(\rho)
 &=\sum_{u,v\ge0}\frac{(-1)^{u+v}\rho^{u+2v}}{u!\,v!}
 \left(1+\frac{k+2+\delta(u+2v)}{m}\right)_{\!u+v}\\[-2pt]
 &\hspace{7em}{}\times\iint_{K\leq 1}R\,P^uQ^v\,dX\,dY ,
\end{aligned}
\end{equation}
where $(a)_0=1$ and $(a)_n=a(a+1)\cdots(a+n-1)$ for $n\ge1$. Moreover, the terms with $k+u$ odd vanish and $I_R(-\rho)=(-1)^k I_R(\rho)$.
\end{proposition}
\begin{proof}
We first regard the coefficients of $P$ and $Q$ as two independent parameters. In polar coordinates $X=r\cos\theta$, $Y=r\sin\theta$, consider the equation
\[
 \begin{aligned}
 r^m K(\cos\theta,\sin\theta)
 &+\tau_1 r^{m+\delta}P(\cos\theta,\sin\theta)\\
 &+\tau_2 r^{m+2\delta}Q(\cos\theta,\sin\theta)=e.
 \end{aligned}
\]
For $e=1$ and $\tau_1=\tau_2=0$, the positive root $r=K(\cos\theta,\sin\theta)^{-1/m}$ is simple. Since the derivative of the left-hand side with
respect to $r$ is equal to
\[
 mr^{m-1}K(\cos\theta,\sin\theta)=\frac{m}{r}>0
\]
at $(e,\tau_1,\tau_2)=(1,0,0)$ and the positive root $r=K(\cos\theta,\sin\theta)^{-1/m}$, by the implicit function theorem and the compactness of $[0,2\pi]$, this root $r=r(\theta,e,\tau_1,\tau_2)$ depends analytically on $\theta,e,\tau_1,\tau_2$ for $(e,\tau_1,\tau_2)$ in a fixed neighborhood of $(1,0,0)$ and $\theta\in[0,2\pi]$. For any homogeneous polynomial $R$ of degree $k$, put
\[
 \mathcal I_R(e,\tau_1,\tau_2)
 =\int_0^{2\pi}\int_0^{r(\theta,e,\tau_1,\tau_2)}
 R(t\cos\theta,t\sin\theta)\,t\,dt\,d\theta,
\]
which is real analytic at $(e,\tau_1,\tau_2)=(1,0,0)$. In particular, $I_R(\rho)=\mathcal I_R(1,\rho,\rho^2)$ is real analytic at $\rho=0$. The same argument shows that $I_R(\rho)$ also depends real analytically on the coefficients of $K$, $P$, $Q$ and $R$.

Implicit differentiation gives
$$
\partial_{\tau_1}r=-r^{m+\delta}P(\cos\theta,\sin\theta)\partial_e r=-P(r\cos\theta,r\sin\theta)\partial_e r.
$$
Differentiating the integral with respect to $\tau_1$, we obtain
\[
 \begin{aligned}
 \partial_{\tau_1}\mathcal I_R
 &=\int_0^{2\pi}R(r\cos\theta,r\sin\theta)\,r\,\partial_{\tau_1}r\,d\theta\\
 &=-\int_0^{2\pi}(RP)(r\cos\theta,r\sin\theta)\,r\,\partial_e r\,d\theta
 =-\partial_e\mathcal I_{RP}.
 \end{aligned}
\]
Similarly, $\partial_{\tau_2}\mathcal I_R=-\partial_e\mathcal I_{RQ}$. Since both equalities hold for any homogeneous polynomial $R$, applying them successively gives
\begin{equation}\label{eq:iteration}
 \partial_{\tau_1}^{u}\partial_{\tau_2}^{v}\mathcal I_R
 =(-1)^{u+v}\partial_e^{u+v}\mathcal I_{RP^uQ^v}.
\end{equation}
For $\tau_1=\tau_2=0$, the oval $K=e$ is obtained from $K=1$ by a dilation of ratio $e^{1/m}$. Hence, by homogeneity, we have
\[
 \mathcal I_{RP^uQ^v}(e,0,0)
 =e^{u+v+\frac{k+2+\delta(u+2v)}{m}}
   \iint_{K\leq 1}RP^uQ^v\,dX\,dY .
\]
Differentiating $u+v$ times with respect to $e$ and putting $e=1$, we obtain
$$
(\partial_e^{u+v}\mathcal I_{RP^uQ^v})(1,0,0)=\bigl(1+(k+2+\delta(u+2v))/m\bigr)_{u+v}\iint_{K\leq 1}RP^uQ^v\,dX\,dY .
$$
It follows from~\eqref{eq:iteration} that the Taylor expansion of $\mathcal I_R(1,\tau_1,\tau_2)$ at $(\tau_1,\tau_2)=(0,0)$ gives~\eqref{eq:moments} on taking $\tau_1=\rho$ and $\tau_2=\rho^2$.

Finally, since $K$ is positive definite, $m$ must be even.
It follows from $\delta=\pm1$ that $P$ is of odd degree
and $Q$ is of even degree. Hence, if $k+u$ is odd, then
$RP^uQ^v$ is a homogeneous polynomial of odd degree.
The change of variables $(X,Y)\mapsto(-X,-Y)$ leaves the domain
$\{K\leq 1\}$ invariant and changes the sign of the integrand. Hence
\[
 \iint_{K\leq 1}RP^uQ^v\,dX\,dY=0.
\]
Thus, only the terms with $k+u$ even contribute to \eqref{eq:moments}. For these terms, $u+2v$ and $k$
have the same parity, which implies that
$I_R(-\rho)=(-1)^kI_R(\rho)$.

\end{proof}

\subsection{Asymptotic expansions near the off-axis centers of \texorpdfstring{$\ann{1},\ldots,\ann{4}$}{A1 to A4}}\label{sec:offcriteria}

We apply Proposition~\ref{prop:moments} to study the zeros of the first Melnikov functions near the off-axis centers. In Section~\ref{sec:zeros} we shall use these expansions to choose $c$ so that the first Melnikov functions on $\ann{3}$ and $\ann{4}$ have a common simple zero.

The period annuli $\ann{1}$ and $\ann{2}$ are symmetric to each other with respect to the $x$-axis, as are $\ann{3}$ and $\ann{4}$. In what follows, let $(u,v)=(1,2)$ or $(3,4)$ and put $\xi=\xi_u$.

Since $D_h^{\ann{v}}$ is the reflection of $D_h^{\ann{u}}$ about
the $x$-axis,
we have $I_{p1}^{\ann{v}}(h)=-I_{p1}^{\ann{u}}(h)$ for $p=0,1$.
Hence, by~\eqref{eq:M1}, it suffices to calculate the two double
integrals in the upper half-plane.

Since $H=V(x)+\tfrac14(y^2-C(x))^2$, we put
$z=(y^2-C(x))/2$. This change of variables is one-to-one for
$y>0$ and its Jacobian determinant is $y$. Thus
$H=V(x)+z^2$ and $dx\,dz=y\,dx\,dy$.
Let $[x_-,x_+]$ be the projection of $\Gamma_h^{\ann{u}}$ onto
the $x$-axis. Then $V(x_\pm)=h$, $x_-<\xi<x_+$, and
$D_h^{\ann{u}}$ is transformed into the domain
\[
 D_h=\{(x,z):x_-<x<x_+,\ z^2<h-V(x)\}.
\]
Integrating first with respect to $z$, we obtain, for $p=0,1$,
\[
 I_{p1}^{\ann{u}}(h)=\iint_{D_h}x^p\,dx\,dz
 =2\int_{x_-}^{x_+}x^p\sqrt{h-V(x)}\,dx.
\]
In order to determine the common zeros of the two Melnikov
functions, put
\[
 Z(h)=\int_{x_-}^{x_+}\sqrt{h-V(x)}\,dx,\qquad
 \mu(h)=\frac{1}{Z(h)}\int_{x_-}^{x_+}x\sqrt{h-V(x)}\,dx.
\]
Thus $2Z(h)$ is the area of $D_h$ and $2Z(h)\mu(h)$ is its first
moment about the $z$-axis. In particular, $\mu(h)$ is the
$x$-coordinate of the centroid of $D_h$. Since
$\sigma_{\ann{u}}=\sigma_{\ann{v}}=1$, it follows from~\eqref{eq:M1} that
\begin{equation}\label{eq:offdirect}
 M_1^{\ann{u}}(h)=2Z(h)(\mu(h)-c),\qquad
 M_1^{\ann{v}}(h)=-M_1^{\ann{u}}(h).
\end{equation}
Hence the common zeros are given by $\mu(h)=c$. We next study
$\mu(h)$ as the oval shrinks to the center.

\begin{proposition}\label{prop:offaxis}
Both $Z(h)$ and $\mu(h)$ admit analytic continuation to $h=V(\xi)$. As $h\to V(\xi)^+$, we have
\[
\begin{aligned}
 Z(h)&=\frac{\pi}{\sqrt{2V''(\xi)}}\bigl(h-V(\xi)\bigr)
       +O\!\left((h-V(\xi))^2\right),\\
 \mu(h)&=\xi-\frac{V'''(\xi)}{4(V''(\xi))^2}\bigl(h-V(\xi)\bigr)
       +O\!\left((h-V(\xi))^2\right).
\end{aligned}
\]
\end{proposition}
\begin{proof}
As $h\to V(\xi)^+$, the domain $D_h$ shrinks to the point
$(\xi,0)$. In order to apply Proposition~\ref{prop:moments},
we rescale $D_h$ so that its boundary tends to an ellipse. For this purpose, put $\rho=\sqrt{h-V(\xi)}$
and make the change of variables
\[
 x=\xi+\rho X,\qquad z=\rho Y.
\]
Since the boundary of $D_h$ is given by $V(x)+z^2=h$,
it follows from $V'(\xi)=0$ and the Taylor expansion of
$V$ at $x=\xi$ that the equation of the transformed
boundary is
\[
 \tfrac12 V''(\xi)X^2+Y^2
 +\rho\,\tfrac16 V'''(\xi)X^3
 +\rho^2\,\tfrac1{24}V^{(4)}(\xi)X^4=1.
\]

Thus we can apply Proposition~\ref{prop:moments} with $m=2$, $\delta=1$, $K=\tfrac12 V''(\xi)X^2+Y^2$, $P=\tfrac16 V'''(\xi)X^3$ and $Q=\tfrac1{24}V^{(4)}(\xi)X^4$. Since $dx\,dz=\rho^2\,dX\,dY$, the two integrals over $D_h$ become
\[
 2Z(h)=\rho^2 I_1(\rho),\qquad
 2Z(h)\mu(h)=\rho^2\bigl(\xi I_1(\rho)+\rho I_X(\rho)\bigr).
\]
Dividing the second equality by the first, we get
$$
\mu(h)=\xi+\rho I_X(\rho)/I_1(\rho).
$$
By Proposition~\ref{prop:moments}, both $I_1$ and $I_X$
are analytic at $\rho=0$. Moreover, $I_1$ is even and
$I_X$ is odd in $\rho$. Since $I_1(0)$ is the area of
the ellipse $D(0)$, we have $I_1(0)>0$. It follows that
both $\rho^2 I_1(\rho)$ and $\rho I_X(\rho)/I_1(\rho)$
are even analytic functions of $\rho$ near $\rho=0$.
Hence their Taylor expansions are convergent power series
in $\rho^2=h-V(\xi)$. This proves that both $Z$ and $\mu$
admit analytic continuation to $h=V(\xi)$.

We now calculate the asymptotic expansions of $Z$ and
$\mu$ as $h\to V(\xi)^+$. By the parity properties of $I_1$ and $I_X$,
we have
\[
 I_1(\rho)=I_1(0)+O(\rho^2),\qquad
 I_X(\rho)=I_X'(0)\rho+O(\rho^3).
\]
Substituting these expansions into the expressions for
$Z$ and $\mu$, we obtain
\[
 \begin{aligned}
 Z(h)&=\frac12 I_1(0)\rho^2+O(\rho^4),\\
 \mu(h)&=\xi+\rho\frac{I_X'(0)\rho+O(\rho^3)}
                         {I_1(0)+O(\rho^2)}\\
       &=\xi+\frac{I_X'(0)}{I_1(0)}\rho^2+O(\rho^4).
 \end{aligned}
\]
Thus it suffices to calculate $I_1(0)$ and $I_X'(0)$.

We have $I_1(0)=\iint_{D(0)}dX\,dY$. To calculate $I_X'(0)$,
we take $R=X$ in~\eqref{eq:moments}. Since $u+2v=1$ only for
$(u,v)=(1,0)$, the coefficient of $\rho$ is
\[
 \begin{aligned}
 I_X'(0)
 &=-\left(1+\frac{1+2+1}{2}\right)
       \iint_{D(0)}XP(X,Y)\,dX\,dY\\
 &=-3\iint_{D(0)}X\cdot\frac{V'''(\xi)}{6}X^3\,dX\,dY\\
 &=-\frac{V'''(\xi)}{2}\iint_{D(0)}X^4\,dX\,dY,
 \end{aligned}
\]
where
\[
 D(0)=\left\{(X,Y)\in\mathbb R^2:
 \frac12 V''(\xi)X^2+Y^2\leq 1\right\}.
\]
Making the change of variables
\[
 X=\sqrt{\frac{2}{V''(\xi)}}r\cos\theta,\qquad
 Y=r\sin\theta,
\]
we have
\[
 \begin{aligned}
 I_1(0)
 &=\sqrt{\frac{2}{V''(\xi)}}
   \int_0^{2\pi}\int_0^1 r\,dr\,d\theta
 =\pi\sqrt{\frac{2}{V''(\xi)}},\\
 \iint_{D(0)}X^4\,dX\,dY
 &=\left(\frac{2}{V''(\xi)}\right)^{5/2}
   \int_0^1 r^5\,dr\int_0^{2\pi}\cos^4\theta\,d\theta\\
 &=\frac{\pi}{8}\left(\frac{2}{V''(\xi)}\right)^{5/2}.
 \end{aligned}
\]
Consequently,
\[
 \frac{I_X'(0)}{I_1(0)}
 =-\frac{V'''(\xi)}{2}
   \frac{\iint_{D(0)}X^4\,dX\,dY}{I_1(0)}
 =-\frac{V'''(\xi)}{4(V''(\xi))^2}.
\]
Substituting the above results into the expansions of
$Z$ and $\mu$ and recalling that $\rho^2=h-V(\xi)$,
we obtain the desired asymptotic expansions.
\end{proof}

\subsection{Asymptotic expansion near the origin for \texorpdfstring{$\ann{0}$}{A₀}}\label{sec:center}
As $h\to0^-$, the oval $\Gamma_h^{\ann{0}}$ shrinks to the center $O_0$. To calculate the asymptotic expansion of $M_2^{\ann{0}}(h)$, we rescale this oval so that it tends to an ellipse of the linear center $dH_2=0$. For this purpose we write $H=H_2+H_3+H_4$, where
\[
 \begin{aligned}
 H_2(X,Y)&=-\tfrac12(bX^2+\alpha_0Y^2),\\
 H_3(X,Y)&=\tfrac{1-b}{3}X^3-\tfrac{\alpha_1}{2}XY^2,\\
 H_4(X,Y)&=\tfrac14(X^4-2\alpha_2X^2Y^2+Y^4).
 \end{aligned}
\]
\begin{proposition}\label{prop:centralexpansion}
The function $M_2^{\ann{0}}(h)$ admits analytic continuation to $h=0$. As $h\to0^-$, we have
\begin{equation}\label{eq:center}
 M_2^{\ann{0}}(h)=q_1h+O(h^2),\qquad
 q_1=\frac{2\pi}{\sqrt{b\alpha_0}}
       \left(d_0+\frac{g_0}{\alpha_0}\right).
\end{equation}
\end{proposition}
\begin{proof}
By~\eqref{eq:M2}, we need the expansions of the double integrals
$I_{p0}^{\ann{0}}(h)$ and $I_{p2}^{\ann{0}}(h)$, $0\leq p\leq2$,
as $h\to0^-$. Since
$H_2$ is negative definite, we put $\rho=\sqrt{-h}$ and make the
change of variables $x=\rho X$, $y=\rho Y$. Dividing the equation
$H(x,y)=h$ by $-\rho^2$, we obtain
\[
 -H_2(X,Y)-\rho H_3(X,Y)-\rho^2 H_4(X,Y)=1.
\]
Thus the transformed oval tends to the boundary of the ellipse
$D_2=\{(X,Y):bX^2+\alpha_0Y^2\leq 2\}$. We can therefore apply
Proposition~\ref{prop:moments} with $m=2$, $\delta=1$,
$K=-H_2$, $P=-H_3$ and $Q=-H_4$.

For $R=X^pY^\ell$ of degree $k=p+\ell$, the above change of variables gives
\[
 I_{p\ell}^{\ann{0}}(h)=\rho^{k+2}I_R(\rho).
\]
By Proposition~\ref{prop:moments}, $I_R$ is analytic at $\rho=0$ and
$I_R(-\rho)=(-1)^kI_R(\rho)$. Hence $\rho^{k+2}I_R(\rho)$ is even
in $\rho$ and has a convergent power series in $\rho^2=-h$.
It follows from~\eqref{eq:M2} that $M_2^{\ann{0}}(h)$ admits
analytic continuation to $h=0$.

We next determine which terms in~\eqref{eq:M2} contribute to the
coefficient of $h$. If $k$ is odd, then $I_R(0)=0$ and
$I_R(\rho)=O(\rho)$. Thus, for $p=1,2$, we have
\[
 I_{p0}^{\ann{0}}(h)=O(\rho^4)=O(h^2),\qquad
 I_{p2}^{\ann{0}}(h)=O(\rho^6)=O(h^3).
\]
Since $I_{02}^{\ann{0}}(h)=O(h^2)$ and the above series can be
differentiated term by term, taking $\sigma_{\ann{0}}=-1$
in~\eqref{eq:M2} gives
\[
 M_2^{\ann{0}}(h)
 =-d_0I_{00}^{\ann{0}}(h)+g_0(I_{02}^{\ann{0}})'(h)+O(h^2).
\]
In particular, we need the term of degree two in $I_{02}^{\ann{0}}(h)$.
By the evenness of $I_1$ and $I_{Y^2}$, we have
\[
 \begin{aligned}
 I_{00}^{\ann{0}}(h)&=-h\iint_{D_2}dX\,dY+O(h^2),\\
 I_{02}^{\ann{0}}(h)&=h^2\iint_{D_2}Y^2\,dX\,dY+O(h^3).
 \end{aligned}
\]
Making the change of variables
$X=\sqrt{2/b}\,r\cos\theta$, $Y=\sqrt{2/\alpha_0}\,r\sin\theta$,
we obtain
\[
 \begin{aligned}
 \iint_{D_2}dX\,dY
 &=\frac{2}{\sqrt{b\alpha_0}}\int_0^{2\pi}\int_0^1 r\,dr\,d\theta
 =\frac{2\pi}{\sqrt{b\alpha_0}},\\
 \iint_{D_2}Y^2\,dX\,dY
 &=\frac{4}{\alpha_0\sqrt{b\alpha_0}}\int_0^1 r^3\,dr
     \int_0^{2\pi}\sin^2\theta\,d\theta
 =\frac{\pi}{\alpha_0\sqrt{b\alpha_0}}.
 \end{aligned}
\]
Consequently,
\[
 M_2^{\ann{0}}(h)
 =\left(\frac{2\pi d_0}{\sqrt{b\alpha_0}}
       +\frac{2\pi g_0}{\alpha_0\sqrt{b\alpha_0}}\right)h+O(h^2),
\]
which gives~\eqref{eq:center}.
\end{proof}

\subsection{Asymptotic expansion at infinity for \texorpdfstring{$\ann{\infty}$}{A∞}}\label{sec:infinity}
We now calculate the asymptotic expansion of $M_2^{\ann{\infty}}(h)$
as $h\to+\infty$. We shall also use the coefficients of this expansion
to compare $M_2^{\ann{\infty}}(h)$ and $M_2^{\ann{0}}(h)$ on their
common interval $(L,0)$.
\begin{proposition}\label{prop:outerexpansion}
As $h\to+\infty$, we have
\begin{equation}\label{eq:outer}
 \frac{M_2^{\ann{\infty}}(h)}{2\pi h}
 =G_0+\frac{G_1}{\sqrt h}+\frac{G_2}{h}+O(h^{-3/2}),\qquad
 G_0=\frac{d_2+d_3}{\sqrt{2(1-\alpha_2)}} .
\end{equation}
The coefficients $G_0,G_1,G_2$ are real analytic functions of $\lambda$.
\end{proposition}
\begin{proof}
As $h\to+\infty$, the oval $\Gamma_h^{\ann{\infty}}$ tends to infinity.
Since the leading homogeneous part of $H$ is of degree four, we put
$\rho=h^{-1/4}$ and make the change of variables $x=X/\rho$, $y=Y/\rho$.
Multiplying the equation $H(x,y)=h$ by $\rho^4$, we obtain
\[
 H_4(X,Y)+\rho H_3(X,Y)+\rho^2 H_2(X,Y)=1.
\]
Since $4H_4=(X^2-Y^2)^2+2(1-\alpha_2)X^2Y^2$ and $\alpha_2<1$,
$H_4$ is positive definite. Thus the transformed oval tends to the
boundary of $D_4=\{(X,Y):H_4(X,Y)\leq 1\}$ as $\rho\to0^+$.

As in the proof of Proposition~\ref{prop:centralexpansion}, we first
calculate the double integrals in~\eqref{eq:M2}. For $R=X^pY^\ell$
of degree $k=p+\ell$, we have
\[
 I_{p\ell}^{\ann{\infty}}(h)=\rho^{-k-2}I_R(\rho).
\]
Applying Proposition~\ref{prop:moments} with $m=4$, $\delta=-1$,
$K=H_4$, $P=H_3$ and $Q=H_2$, we see that the term corresponding
to $(u,v)$ in $I_{p\ell}^{\ann{\infty}}(h)$ contains the factor
$\rho^{u+2v-k-2}$. Moreover, this term vanishes if $k+u$ is odd.
Hence we can collect the nonzero terms according to the powers of
$\rho^2=h^{-1/2}$.

More precisely, writing $u+2v=k+2j-2$, we have
\[
 \rho^{u+2v-k-2}=\rho^{2j-4}=h^{1-j/2},\qquad
 1+\frac{k+2-u-2v}{4}=2-\frac j2.
\]
For a homogeneous polynomial $R$ of degree $k$ and any integer $j$, put
\begin{equation}\label{eq:fixedmoment}
 b_j(R)=\frac1{2\pi}\sum_{u+2v=k+2j-2}
   \frac{(-1)^{u+v}(2-j/2)_{u+v}}{u!\,v!}
   \iint_{D_4}R\,H_3^uH_2^v\,dX\,dY .
\end{equation}
Here and below an empty sum is understood to be zero. Since $u+2v\geq0$,
we have $j\geq 1-\lfloor k/2\rfloor$. It follows from~\eqref{eq:moments}
that for all sufficiently large $h$,
\[
 \frac{I_{p\ell}^{\ann{\infty}}(h)}{2\pi}
 =\sum_{j\geq 1-\lfloor k/2\rfloor} b_j(X^pY^\ell)h^{1-j/2}.
\]

We now substitute these expansions into~\eqref{eq:M2}. For
$I_{p0}^{\ann{\infty}}$ and $I_{02}^{\ann{\infty}}$, $0\leq p\leq2$,
the least possible index is nonnegative. For $I_{p2}^{\ann{\infty}}$
we have $k=p+2$, and we need to differentiate the above convergent
series with respect to $h$. Thus
\[
 \begin{aligned}
 \frac{(I_{p2}^{\ann{\infty}})'(h)}{2\pi}
 &=\sum_{i\geq-\lfloor p/2\rfloor}
    \left(1-\frac i2\right)b_i(X^pY^2)h^{-i/2}\\
 &=\sum_{j\geq 2-\lfloor p/2\rfloor}
    \left(2-\frac j2\right)b_{j-2}(X^pY^2)h^{1-j/2},
 \end{aligned}
\]
where we have put $j=i+2$ in the second equality. Consequently,
$M_2^{\ann{\infty}}(h)/(2\pi h)$ has a convergent power series in
$h^{-1/2}$. Taking the first three terms, we obtain~\eqref{eq:outer} with
\begin{equation}\label{eq:G}
 G_j=\sum_{p=0}^2d_p\, b_j(X^p)+d_3 b_j(Y^2)
      -\left(2-\tfrac j2\right)\sum_{p=0}^2g_p\,b_{j-2}(X^pY^2),\qquad j=0,1,2 .
\end{equation}
By the proof of Proposition~\ref{prop:moments}, the coefficients
$b_j(R)$ depend real analytically on the coefficients of $H_2,H_3$
and $H_4$. Hence $G_0,G_1$ and $G_2$ are real analytic functions of
$\lambda$.

It remains to calculate $G_0$. The differentiated integrals above
start with $j\geq1$. Also, by~\eqref{eq:fixedmoment}, $b_0(1)=b_0(X)=0$,
and for $R=X^2$ or $Y^2$ only $(u,v)=(0,0)$ contributes to $b_0(R)$.
Thus
\[
 G_0=d_2b_0(X^2)+d_3b_0(Y^2).
\]
Since $D_4$ is symmetric under the interchange of $X$ and $Y$, we have
\[
 b_0(X^2)=b_0(Y^2)=\frac1{4\pi}\iint_{D_4}(X^2+Y^2)\,dX\,dY.
\]
To calculate this integral, put $m=(1+\alpha_2)/2$. In polar coordinates
the equation of $\partial D_4$ becomes $r^4(1-m\sin^2 2\theta)=4$.
Integrating first with respect to $r$, we obtain
\[
 b_0(X^2)=\frac1{4\pi}\int_0^{2\pi}\frac{d\theta}{1-m\sin^2 2\theta}
 =\frac{2}{\pi}\int_0^{\pi/4}\frac{d\theta}{1-m\sin^2 2\theta}.
\]
Making the change of variable $t=\tan 2\theta$ in the last integral,
we get
\[
 b_0(X^2)=\frac1\pi\int_0^\infty\frac{dt}{1+(1-m)t^2}
 =\frac1{2\sqrt{1-m}}=\frac1{\sqrt{2(1-\alpha_2)}}.
\]
This gives the expression of $G_0$ in~\eqref{eq:outer}.
\end{proof}

\subsection{Asymptotic expansions at \texorpdfstring{$S_1$ for $\ann{0},\ann{\infty}$ and $\ann{7}$}{S1 for A0, A∞ and A7}}\label{sec:saddles}
In this subsection we study the relation among the second Melnikov functions on $\ann{0}$, $\ann{\infty}$ and $\ann{7}$ near the saddle level $H=L$. We first compare the two functions on $\ann{0}$ and $\ann{\infty}$, whose energy intervals have the common part $(L,0)$.

\begin{proposition}\label{prop:trace}
For $H(S_1)<h<0$, we have
\begin{equation}\label{eq:trace}
 M_2^{\ann{\infty}}(h)-M_2^{\ann{0}}(h)=4\pi(G_0h+G_2).
\end{equation}
The identity also holds for all sufficiently small $h\geq0$, where
we use the analytic continuation of $M_2^{\ann{0}}$ given by
Proposition~\ref{prop:centralexpansion}.
\end{proposition}
\begin{proof}
We first prove~\eqref{eq:trace} for $h<0$ sufficiently close to zero.
Since $\sigma_{\ann{\infty}}=1$ and $\sigma_{\ann{0}}=-1$, it follows
from~\eqref{eq:M2} that the difference of the two Melnikov functions
can be expressed in terms of the sums
$I_{p\ell}^{\ann{\infty}}(h)+I_{p\ell}^{\ann{0}}(h)$ and their
derivatives. We shall show that each of these sums is a polynomial
in $h$ and determine its coefficients by using the preceding expansion
at infinity.

In polar coordinates $x=r\cos\theta$, $y=r\sin\theta$, the equation
$H(x,y)=h$ becomes
\begin{equation}\label{eq:radial}
 ar^4+Br^3+Dr^2=h,
\end{equation}
where
\[
 a=H_4(\cos\theta,\sin\theta)>0,\quad
 B=H_3(\cos\theta,\sin\theta),\quad
 D=H_2(\cos\theta,\sin\theta)<0 .
\]
Since $D<0$ uniformly in $\theta$, we can take $r_0>0$ so small that
the left-hand side of~\eqref{eq:radial} is negative at both $r=r_0$
and $r=-r_0$ for all $\theta$. It vanishes at $r=0$ and tends to
$+\infty$ as $r\to\pm\infty$. Hence, for $h<0$ sufficiently close
to zero, there is one root in each of the intervals
\[
 (-\infty,-r_0),\quad (-r_0,0),\quad (0,r_0),\quad (r_0,+\infty).
\]
The two positive roots give the radii of the central and exterior
ovals, respectively. The two negative roots are the negatives of
the corresponding radii at the angle $\theta+\pi$.

Put $\nu=p+\ell+2$ and denote by $\mathcal P_\nu$ the sum of the
$\nu$th powers of all four roots of~\eqref{eq:radial}. In calculating
each double integral in polar coordinates, integration with respect
to $r$ gives the $\nu$th power of the corresponding radius divided
by $\nu$. Moreover, replacing $\theta$ by $\theta+\pi$ multiplies
$\cos^p\theta\sin^\ell\theta$ by $(-1)^{p+\ell}$. Since
$(-1)^{p+\ell+\nu}=1$, the two negative roots give the same
contribution after integration as the two positive roots. Thus
\begin{equation}\label{eq:powers}
 U_{p\ell}(h):=I_{p\ell}^{\ann{\infty}}(h)+I_{p\ell}^{\ann{0}}(h)
 =\frac1{2\nu}\int_0^{2\pi}\cos^p\theta\sin^\ell\theta\,\mathcal P_\nu\,d\theta .
\end{equation}
By Newton's identities, $\mathcal P_\nu$ is a polynomial in $h$
whose coefficients depend on $\theta$. Consequently, the right-hand
side of~\eqref{eq:powers} defines a polynomial $U_{p\ell}$ for all $h$.

We can now determine this polynomial by taking $h>0$ sufficiently
large in the right-hand side of~\eqref{eq:powers}. For this purpose,
we express all four roots in terms of the radius $r(\theta,\rho)$
of the exterior oval, where $\rho=h^{-1/4}$. Multiplying~\eqref{eq:radial} by $\rho^4$, we obtain
\[
 a(\rho r)^4+\rho B(\rho r)^3+\rho^2D(\rho r)^2=1.
\]
At $\rho=0$ the positive root of this equation in $\rho r$ is
$a^{-1/4}$, at which the derivative of the left-hand side with
respect to $\rho r$ is $4a^{1/4}>0$. By the implicit function theorem
and the compactness of $[0,2\pi]$, $\rho r(\theta,\rho)$ admits
analytic continuation to a complex neighborhood of $\rho=0$
independent of $\theta$.

If $\zeta^4=1$, replacing $\rho$ by $\zeta\rho$ leaves
$h=\rho^{-4}$ unchanged. Hence $r(\theta,\zeta\rho)$ is also
a root of~\eqref{eq:radial}. Since the leading terms
$a^{-1/4}/(\zeta\rho)$ are distinct, the four roots are
\[
 r(\theta,\rho),\quad r(\theta,-\rho),\quad
 r(\theta,i\rho),\quad r(\theta,-i\rho).
\]
It suffices to consider $p+\ell\leq4$ in view of~\eqref{eq:M2}.
For these values of $p$ and $\ell$, the expansion obtained in the
proof of Proposition~\ref{prop:outerexpansion} gives
\[
 \frac1\nu\int_0^{2\pi}\cos^p\theta\sin^\ell\theta\,
             r(\theta,\rho)^\nu\,d\theta
 =I_{p\ell}^{\ann{\infty}}(\rho^{-4})
 =2\pi\sum_{j\geq-1} b_j(X^pY^\ell)\rho^{2j-4}.
\]
The integral on the left has a convergent Laurent expansion in $\rho$.
We can therefore replace $\rho$ by $\zeta\rho$ in this expansion
to obtain the contributions of the other three roots.
Since
\[
 \sum_{\zeta^4=1}\zeta^{2j-4}
 =\begin{cases}4,&j\ \text{even},\\0,&j\ \text{odd},\end{cases}
\]
only $j=0$ and $j=2$ give nonnegative powers of $h$ after summation.
Taking into account the factor $1/2$ in~\eqref{eq:powers}, we obtain
\[
 \begin{aligned}
 U_{p\ell}(h)
 &=\frac12\cdot 2\pi\sum_{j\geq-1}b_j(X^pY^\ell)\rho^{2j-4}
                        \sum_{\zeta^4=1}\zeta^{2j-4}\\
 &=4\pi\bigl(b_0(X^pY^\ell)h+b_2(X^pY^\ell)\bigr)+O(h^{-1}).
 \end{aligned}
\]
Since $U_{p\ell}(h)$ is a polynomial in $h$, the remainder is also
a polynomial. It tends to zero as $h\to+\infty$ and hence vanishes
identically. In particular,
$U'_{p2}(h)=4\pi b_0(X^pY^2)$ for $0\leq p\leq2$.

Returning to $h<0$ sufficiently close to zero, we obtain
from~\eqref{eq:M2} and~\eqref{eq:G} that
\[
 \begin{aligned}
 M_2^{\ann{\infty}}(h)-M_2^{\ann{0}}(h)
 &=\sum_{p=0}^2d_p U_{p0}(h)+d_3U_{02}(h)
    -\sum_{p=0}^2g_p U'_{p2}(h)\\
 &=4\pi(G_0h+G_2).
 \end{aligned}
\]
Since both Melnikov functions are analytic on $(L,0)$, the identity
holds throughout this interval. The exterior oval is regular at $h=0$.
Thus, by Proposition~\ref{prop:centralexpansion}, both sides of
\eqref{eq:trace} are analytic at $h=0$ and the identity also holds
for all sufficiently small $h\geq0$.
\end{proof}

We now compare the two expansions as $h\to L^+$ with that of $M_2^{\ann{7}}(h)$ as $h\to L^-$. For the local expansion at a saddle, see \cite{li2004}. For the first Melnikov functions near a double homoclinic loop, see \cite{tianhan} and \cite{hyl2023}. For the second Melnikov functions in \eqref{eq:M2}, we need to compare
both the analytic and the logarithmic terms on the two sides of $L$.

For this purpose, put $s=(h-L)/|L|$ and $h(s)=L+|L|s$. By
Proposition~\ref{prop:trace}, the difference of the two functions
for $s>0$ is given by $U(s)=4\pi(G_0h(s)+G_2)$.

\begin{proposition}\label{prop:shared}
The second Melnikov functions on $\ann{0}$, $\ann{\infty}$
and $\ann{7}$ admit the following convergent expansions
at $h=L$.
\begin{equation}\label{eq:shared}
\begin{aligned}
 M_2^{\ann{0}}(h(s))&=D(s), &&s\to0^+,\\
 M_2^{\ann{\infty}}(h(s))&=D(s)+U(s), &&s\to0^+,\\
 M_2^{\ann{7}}(h(s))&=2D(s)+U(s), &&s\to0^-,
\end{aligned}
\end{equation}
where
\[
 D(s)=P(s)+B(s)\log|s|.
\]
The functions $P(s)$ and $B(s)$ are real analytic at
$s=0$ and depend real analytically on the parameters
$\lambda$. Moreover, $B(0)=0$.
\end{proposition}

%\begin{proposition}\label{prop:shared}
%There exist functions $P$ and $B$ real analytic in $s$ and the parameters near $s=0$, with $B(0)=0$, such that, writing $D(s)=P(s)+B(s)\log|s|$, we have
%\begin{equation}\label{eq:shared}
%\begin{array}{rll}
% M_2^{\ann{0}}(h(s))&=D(s),&s>0,\\
% M_2^{\ann{\infty}}(h(s))&=D(s)+U(s),&s>0,\\
% M_2^{\ann{7}}(h(s))&=2D(s)+U(s),&s<0
%\end{array}
%\end{equation}
%for all sufficiently small $|s|>0$.
%\end{proposition}
\begin{proof}
The level $H=L$ contains just one saddle $S_1=(-1,0)$. The two
homoclinic loops through $S_1$ are the limits of the ovals of
$\ann{0}$ and $\ann{\infty}$ as $h\to L^+$. Their union is the
limit of the oval of $\ann{7}$ as $h\to L^-$. In order to compare the three expansions, we first
write each Melnikov function as the derivative of a single double
integral.

For any polynomial $Q(x,y)$, integration by parts with respect to
$y$ gives
\[
 \iint_{D_h^{\mathcal A}}Q\,\partial_y H\,dx\,dy
 =\iint_{D_h^{\mathcal A}}(h-H)\partial_y Q\,dx\,dy,
\]
since $h-H$ vanishes on $\Gamma_h^{\mathcal A}$. For the same reason,
differentiating the right-hand side with respect to $h$ gives
$\iint_{D_h^{\mathcal A}}\partial_y Q\,dx\,dy$.
Taking $Q=d(x)y+\tfrac{d_3}{3}y^3$, we have
$\partial_y Q=d(x)+d_3y^2$. Hence~\eqref{eq:M2} becomes
\begin{equation}\label{eq:weighted}
 M_2^{\mathcal A}(h)=\sigma_{\mathcal A}\frac{d}{dh}
   \iint_{D_h^{\mathcal A}} f(x,y)\,dx\,dy,\qquad
 f(x,y)=Q(x,y)\partial_y H-g(x)y^2.
\end{equation}
In particular, $f(S_1)=0$. We shall see that this implies $B(0)=0$.

We now introduce local coordinates in which the equation of the
level curve $H=h(s)$ takes the form $uv=s$. Since $F'(-1)=0$ and
$F''(-1)=1+b$, we can write $F(x)-L=(x+1)^2U_0(x+1)$, where
$U_0(0)=(1+b)/2>0$. It follows that
\[
 H-L=(x+1)^2U_0(x+1)-y^2\left(\frac{C(x)}2-\frac{y^2}4\right).
\]
Since $C(-1)>0$, we can factor the right-hand side by putting
\[
 \begin{aligned}
 \sqrt{|L|}\,u&=(x+1)\sqrt{U_0(x+1)}+y\sqrt{C(x)/2-y^2/4},\\
 \sqrt{|L|}\,v&=(x+1)\sqrt{U_0(x+1)}-y\sqrt{C(x)/2-y^2/4}.
 \end{aligned}
\]
Then $H=L+|L|uv$. Moreover, at $S_1$ we have
\[
 \det D_{(x,y)}(u,v)
 =-\frac{2}{|L|}\sqrt{U_0(0)}\sqrt{\frac{C(-1)}{2}}
 =-\frac{\sqrt{(1+b)C(-1)}}{|L|}<0.
\]
Thus $u,v$ are real analytic coordinates near $S_1$.

We next determine the direction of the flow in these coordinates.
Put $J=|\det D_{(u,v)}(x,y)|$. Since
$\partial_x u\,\partial_y v-\partial_y u\,\partial_x v=-1/J$,
it follows from~\eqref{eq:H} that
\[
 \dot u=-\partial_x u\,\partial_y H+\partial_y u\,\partial_x H
       =\frac{|L|}{J}u,\qquad
 \dot v=-\frac{|L|}{J}v .
\]
Hence $|u|$ increases and $|v|$ decreases along each branch of
$uv=s$ for $s\ne0$. In particular, for $a>0$ sufficiently small
and $0<|s|<a^2$, the orbit enters the square $|u|,|v|\leq a$ at
$v=\tau a$ and leaves it at $u=\sigma a$, where
$\sigma,\tau\in\{1,-1\}$ and $\sigma\tau$ has the sign of $s$.

We first calculate the contribution of one such passage
to~\eqref{eq:weighted}. In the square we have $dx\,dy=J\,du\,dv$.
For fixed $u$, the boundary is given by $v=s/u$ and thus
$\partial_h v=1/(|L|u)$. Since $D_h^{\mathcal A}$ expands
for $\sigma_{\mathcal A}=1$ and shrinks for $\sigma_{\mathcal A}=-1$,
the factor $\sigma_{\mathcal A}$ in~\eqref{eq:weighted} gives the
same weight $|\partial_h v|=1/(|L||u|)$ in both cases.
Along the passage $|u|$ increases, so that $d|u|/|u|=du/u$.
Thus the contribution of this passage is
\[
 \int_{s/(\tau a)}^{\sigma a}
 \left.\frac{f(x(u,v),y(u,v))J(u,v)}{|L|}\right|_{v=s/u}
 \frac{du}{u}.
\]
Expanding $fJ/|L|$ in the local coordinates, we write
\[
 \frac{f(x(u,v),y(u,v))J(u,v)}{|L|}
   =\sum_{i,j\geq0}w_{ij}u^iv^j,\qquad
 w_{00}=\frac{f(S_1)J(0,0)}{|L|}=0.
\]
Choose $a$ so small that $\sum_{i,j}|w_{ij}|a^{i+j}<\infty$.
Substituting $v=s/u$, we may integrate the series term by term.
For each monomial we obtain
\begin{equation}\label{eq:passage}
 \int_{s/(\tau a)}^{\sigma a}u^i\left(\frac{s}{u}\right)^j\frac{du}{u}
 =\begin{cases}
 \dfrac{(\sigma a)^{i-j}s^j-(\tau a)^{j-i}s^i}{i-j},& i\ne j,\\[6pt]
 s^j\bigl(2\log a-\log|s|\bigr),& i=j.
 \end{cases}
\end{equation}
For $i\ne j$ the polynomial on the right-hand side of~\eqref{eq:passage}
is bounded in modulus by $2a^{i+j}$ for $|s|\leq a^2$. Thus the
sum of these terms with coefficients $w_{ij}$ is analytic at $s=0$.
For $i=j$, the terms containing $2\log a$ also give an analytic
function of $s$. The remaining terms give $B(s)\log|s|$, where
\[
 B(s)=-\sum_{j\geq1}w_{jj}s^j.
\]
In particular, $B(0)=0$, and $B(s)$ is independent of the entrance
and the exit.

We now compare the analytic parts of these integrals. For $s>0$,
the branch with $u,v>0$ meets the $x$-axis to the right of $S_1$,
and the branch with $u,v<0$ meets it to the left. In view of
Figure~\ref{fig:phase}, we have the following two cases.
\begin{itemize}
\item For $s>0$, the ovals in $\ann{0}$ and $\ann{\infty}$ make
one passage each, with $(\sigma,\tau)=(+,+)$ and $(-,-)$,
respectively.
\item For $s<0$, the oval in $\ann{7}$ makes two passages, with
$(\sigma,\tau)=(+,-)$ and $(-,+)$.
\end{itemize}
For $i\ne j$, the first term in the numerator in~\eqref{eq:passage}
depends on $\sigma$ alone and the second on $\tau$ alone. Each of
the two exits and each of the two entrances occurs exactly once in
either case. Hence the sum of the two passage integrals has the same
analytic part on both sides of $s=0$, and its logarithmic term is
$2B(s)\log|s|$.

It remains to consider the contribution of the two regular arcs
outside the square. By~\eqref{eq:periods}, the contribution of each
arc to~\eqref{eq:weighted} is the integral of $f(x(t),y(t))$ with
respect to the Hamiltonian time $t$ along this arc. At $s=0$ each
arc joins an exit section to an entrance section in finite time.
At the entrance $v=\tau a$ we have $\dot v=-|L|\tau a/J\ne0$.
By the analytic dependence of the flow on the initial point and
the implicit function theorem, the time needed to reach this
section is analytic in $s$ at $s=0$. Hence so is the contribution
of each arc. Each arc is traversed once
in the direction of the flow on either side of $s=0$. The same
argument applies when the parameters vary in a sufficiently small
neighborhood, since the coordinate change and the flow depend
analytically on the parameters.

Denote the analytic part of $M_2^{\ann{0}}(h(s))$ by $P(s)$.
Then for $s>0$ we have $M_2^{\ann{0}}(h(s))=P(s)+B(s)\log s$
and, by Proposition~\ref{prop:trace},
$M_2^{\ann{\infty}}(h(s))=P(s)+U(s)+B(s)\log s$.
By the above comparison, for $s<0$ the analytic parts add up to
$2P(s)+U(s)$ and the logarithmic term is $2B(s)\log|s|$. Hence
$M_2^{\ann{7}}(h(s))=2D(s)+U(s)$, as desired.
\end{proof}

\section{Simultaneous bifurcations of limit cycles}\label{sec:zeros}
In this section we first give sufficient conditions for the simultaneous bifurcation of limit cycles from several period annuli of system~\eqref{eq:H}. We then apply these results to prove Theorem~\ref{thm:main}.

\subsection{Simultaneous bifurcations from the period annuli}\label{sec:criterion}
We begin with the three period annuli $\ann{0},\ann{\infty}$ and $\ann{7}$ having the common critical value $L$. Throughout this section, the numbers in a triple refer to these annuli in this order.

In the notation of Proposition~\ref{prop:shared}, write
\[
 P(s)=p_0+\sum_{j\ge1}p_js^j,\qquad B(s)=\sum_{j\ge1}\beta_js^j.
\]
We first determine how the three limits at $h=L$ depend on the
parameters. Denote by $u$ and $v$ the limits of $M_2^{\ann{0}}$
and $M_2^{\ann{\infty}}$, respectively, as $h\to L^+$.
Since $B(0)=0$, we have $B(s)\log|s|\to0$ as $s\to0$.
Hence, by~\eqref{eq:shared},
\begin{equation}\label{eq:s3limits}
 u=p_0,\qquad v=p_0+4\pi(G_0L+G_2),\qquad
 \lim_{h\to L^-}M_2^{\ann{7}}(h)=u+v .
\end{equation}
It follows from~\eqref{eq:M2} that, for fixed values of the other
parameters, $u$ and $v$ are affine functions of $d_0,d_1$.
We shall vary these two parameters to change the signs of the
limits in~\eqref{eq:s3limits}. For this purpose, put
\[
 \mathcal D=\det D_{(d_0,d_1)}(u,v)
  =4\pi\det D_{(d_0,d_1)}(p_0,G_2).
\]
Indeed, subtracting $u$ from $v$ leaves the determinant unchanged,
and neither $L$ nor $G_0$ depends on $d_0,d_1$.

In what follows, a sign change on a closed interval means that
the values at its endpoints have opposite signs. We count zeros
by choosing disjoint compact intervals of sign change in each
open energy interval. The signs at the endpoints of any finite
collection of such intervals persist under sufficiently small
variations of the parameters.

\begin{proposition}\label{prop:s3pairs}
Suppose that $u=v=0$ and $\mathcal D\ne0$. Assume that, for $s>0$ sufficiently small,
\begin{equation}\label{eq:s3signs}
 M_2^{\ann{0}}(h(s))<0,\qquad M_2^{\ann{\infty}}(h(s))<0,\qquad
 M_2^{\ann{7}}(h(-s))>0 .
\end{equation}
Let $n_0,n_\infty,n_7$ be the numbers of prescribed disjoint intervals of sign change on the respective annuli. By arbitrarily small variations of $d_0,d_1$ alone, each of the following lower bounds for the numbers of sign-changing zeros can be attained.
\[
 \begin{gathered}
 (n_0+1,n_\infty+1,n_7),\qquad (n_0,n_\infty+1,n_7+1),\\
 (n_0+1,n_\infty,n_7+1).
 \end{gathered}
\]
\end{proposition}
\begin{proof}
Choose $s>0$ so small that~\eqref{eq:s3signs} holds and all the
prescribed intervals lie outside $[h(-s),h(s)]$. We keep this $s$
fixed and vary $d_0,d_1$ so little that the signs in~\eqref{eq:s3signs}
and those at the endpoints of the prescribed intervals are preserved.

Since $\mathcal D\ne0$, we may take $u,v$ as local coordinates
in the $(d_0,d_1)$-plane. By~\eqref{eq:s3limits}, the three limits
at $L$ are $u,v,u+v$, respectively. For $\delta>0$ sufficiently
small, we have the following three choices.
\begin{itemize}
\item If $(u,v)=(\delta,\delta)$, then $u>0$ and $v>0$.
\item If $(u,v)=(-2\delta,\delta)$, then $v>0$ and $u+v<0$.
\item If $(u,v)=(\delta,-2\delta)$, then $u>0$ and $u+v<0$.
\end{itemize}
In each case two limits have signs opposite to the corresponding
values in~\eqref{eq:s3signs}. On each of these two annuli, take
a regular level sufficiently close to $L$ so that the Melnikov
function has the sign of its limit there. Together with $h(s)$
or $h(-s)$, this gives a new interval of sign change disjoint from
the prescribed intervals. The three choices give the three triples
in the order stated.
\end{proof}

We next study how many zeros can bifurcate simultaneously from
$h=L$ when the first several coefficients in the expansions
in~\eqref{eq:shared} vanish. If $G_0=G_2=0$, then $U(s)\equiv0$,
so it suffices at first to study the zeros of $D(s)$ on the two
sides of $s=0$. For a positive integer $m$, put
\begin{equation}\label{eq:Phi}
 \Phi_m=\bigl(G_0,G_2,p_0,(\beta_j,p_j)_{1\le j<m}\bigr).
\end{equation}
In particular, $\Phi_1=(G_0,G_2,p_0)$. A superscript $*$ denotes evaluation at $\lambda=\lambda_*$.

For $k=2m-1$, the numbers in~\eqref{eq:localcounts} agree with those
obtained by Xu, Yang and Han~\cite[Theorem~1.1]{xyh2024} near a double
homoclinic loop. In our case, by Proposition~\ref{prop:trace}, the
difference of the two Melnikov functions for $s>0$ is affine in $s$.
Hence the coefficients of $s^j$ in their analytic parts coincide for
$j\geq2$. In particular, for $m\geq3$ the $m-2$ pairs of coefficients
with $2\leq j\leq m-1$ give identical rows in the corresponding
Jacobian matrix. Its rank is therefore at most $3m-1-(m-2)=2m+1$,
whereas their theorem requires rank $3m-1$. We modify their argument
as follows.

\begin{proposition}\label{prop:local}
Suppose that for some $\lambda_*$ satisfying the hypotheses of Section~\ref{sec:geometry} we have
\begin{equation}\label{eq:rank}
 \Phi_m(\lambda_*)=0,\qquad \operatorname{rank}D_\lambda\Phi_m(\lambda_*)=2m+1,
 \qquad \beta_m^*\ne0.
\end{equation}
For every sufficiently small $\delta>0$ and every neighborhood of $\lambda_*$ there are three choices of parameters in this neighborhood for which the respective numbers of sign-changing zeros of the second Melnikov functions in $0<|s|<\delta$ are at least
\begin{equation}\label{eq:localcounts}
 \begin{gathered}
 (2m-1,2m-1,m-1),\\
 (2m-2,2m-1,m),\qquad (2m-1,2m-2,m).
 \end{gathered}
\end{equation}
In each case the total is at least $5m-3$, and the sign of $G_0\ne0$ can be prescribed. If $\mathcal D^*\ne0$, the three choices can be made to differ only in $d_0,d_1$.
\end{proposition}
\begin{proof}
By~\eqref{eq:rank}, the Jacobian matrix $D_\lambda\Phi_m(\lambda_*)$
has a nonzero minor of order $2m+1$. Fixing the parameters outside
the corresponding columns and applying the implicit function
theorem, we may take the components of $\Phi_m$ as independent
parameters near zero. We first suppose that $\beta_m^*>0$.

Let $G_0=G_2=p_0=0$. By~\eqref{eq:shared}, the two Melnikov functions
on $\ann{0}$ and $\ann{\infty}$ are both equal to $D(s)$ for $s>0$,
and the one on $\ann{7}$ is equal to $2D(s)$ for $s<0$. Hence each
positive zero of $D(s)$ gives a zero on each of the first two annuli,
and each negative zero gives a zero on the third annulus.
At $\lambda=\lambda_*$ we have
\[
 D^*(s)=s^m\bigl(\beta_m^*\log|s|+O(1)\bigr).
\]
Starting with this expansion, we shall vary successively
$p_{m-1},\beta_{m-1},\ldots,p_1,\beta_1$. We show that varying each
pair $p_j,\beta_j$ in this order gives two more positive zeros
and one more negative zero of $D(s)$.

For $j=m-1,\ldots,1$, suppose that $p_i=\beta_i=0$ for $1\leq i\leq j$
and $\beta_{j+1}>0$. Then
\[
 D(s)=s^{j+1}\bigl(\beta_{j+1}\log|s|+O(1)\bigr).
\]
Since $\log|s|\to-\infty$ as $s\to0$, we can take $0<s_0<\delta$
so small that
\[
 D(s_0)<0,\qquad (-1)^jD(-s_0)>0.
\]
If some intervals of sign change have already been obtained, we
choose $s_0$ so that they lie outside $[-s_0,s_0]$. In the following
two variations we preserve the strict signs at the endpoints of
all these intervals and at $\pm s_0$.
\begin{itemize}
\item Keeping $\beta_j=0$ and all the lower order coefficients zero,
take $0<p_j\ll\beta_{j+1}$. Then
\[
 D(s)=s^j\bigl(p_j+\beta_{j+1}s\log|s|+O(s)\bigr).
\]
Since $s\log|s|\to0$ as $s\to0$, we can choose $s_1\in(0,s_0)$
such that $D(s_1)>0$ and $(-1)^jD(-s_1)>0$. Thus $D(s)$ changes
sign on $[s_1,s_0]$.
\item Next, take $0<\beta_j\ll p_j$ so small that the signs at
$\pm s_1$ are also preserved. Leaving the lower order coefficients
equal to zero, we have
\[
 D(s)=s^j\bigl(\beta_j\log|s|+p_j+O(s\log|s|)\bigr).
\]
Now $\beta_j\log|s|+p_j\to-\infty$ as $s\to0$. Thus there exists
$s_2\in(0,s_1)$ such that $D(s_2)<0$ and $(-1)^jD(-s_2)<0$.
It follows that $D(s)$ changes sign on both $[s_2,s_1]$ and
$[-s_1,-s_2]$.
\end{itemize}
We may shorten the two positive intervals slightly at their common
endpoint $s_1$ so that they are disjoint. Since $\beta_j>0$ and
all the coefficients of lower order still vanish, we can repeat
the argument with $j$ replaced by $j-1$. After $m-1$ such steps,
$D(s)$ has at least $2m-2$ positive and $m-1$ negative sign-changing
zeros. Hence the numbers of zeros on the three annuli are at least
\[
 (2m-2,\,2m-2,\,m-1).
\]
Moreover, $\beta_1>0$. For $m=1$ this inequality already holds
at $\lambda_*$ and the above variations are unnecessary.

We next prescribe the sign of $G_0$ while keeping $u=v=0$.
By~\eqref{eq:s3limits}, the Jacobian determinant of the change
from $(G_0,G_2,p_0)$ to $(G_0,u,v)$ at $\lambda_*$ is
\[
 \begin{vmatrix}
 1&0&0\\
 0&0&1\\
 4\pi L^*&4\pi&1
 \end{vmatrix}=-4\pi\ne0.
\]
Here the terms involving the derivatives of $L$ vanish since
$G_0^*=0$. Thus we can use $G_0,u,v$ as independent parameters
together with the remaining components of $\Phi_m$.

Take $0<|G_0|\ll\beta_1$ with the prescribed sign, preserving all
the intervals of sign change already obtained. Since $u=v=0$,
we have $p_0=0$ and $G_0L+G_2=0$, so that $U(s)=4\pi|L|G_0s$.
By~\eqref{eq:shared}, as $s\to0^+$ we obtain
\[
 \begin{aligned}
 M_2^{\mathcal A}(h(s))
    &=\beta_1s\log s+O(s),\qquad \mathcal A=\ann{0},\ann{\infty},\\
 M_2^{\ann{7}}(h(-s))&=-2\beta_1s\log s+O(s).
 \end{aligned}
\]
Thus~\eqref{eq:s3signs} holds. Varying $u,v$ as in the proof of
Proposition~\ref{prop:s3pairs}, with $G_0$ fixed, we obtain one
additional zero on each of any two prescribed annuli. Adding
$(1,1,0)$, $(0,1,1)$ or $(1,0,1)$ to the preceding triple
gives~\eqref{eq:localcounts}.

If $\beta_m^*<0$, we apply the same argument to the negatives of the
three functions, choosing the sign of $-G_0$ accordingly.
Finally, if $\mathcal D^*\ne0$, then $\mathcal D\ne0$ after the
above sufficiently small variations. By Proposition~\ref{prop:s3pairs},
the last three choices of $u,v$ can then be realized by varying only
$d_0,d_1$, which leaves $G_0$ unchanged.
\end{proof}

We now use the expansions at the origin and at infinity to obtain further limit cycles away from the saddle level. On $\ann{7}$ it suffices to determine the sign of $M_2^{\ann{7}}$ at one regular level.

\begin{corollary}\label{cor:global}
In addition to~\eqref{eq:rank}, suppose that $\mathcal D^*\ne0$ and that, for some $h_*\in(R^*,L^*)$,
\[
 \beta_m^*>0,\qquad q_1^*<0,\qquad G_1^*>0,\qquad
 (-1)^m M_2^{\ann{7}}(h_*;\lambda_*)>0 .
\]
Then the three choices in Proposition~\ref{prop:local} can be made so that the numbers of limit cycles bifurcating from $\ann{0},\ann{\infty},\ann{7}$ are respectively at least
\begin{equation}\label{eq:global}
 (2m,2m+3,m),\quad (2m-1,2m+3,m+1),\quad(2m,2m+2,m+1).
\end{equation}
With the same choice of $c$ in all three cases, at least one further limit cycle bifurcates from each of $\ann{3}$ and $\ann{4}$. The total number is therefore at least $5m+5$ in each case.
\end{corollary}
\begin{proof}
The zeros obtained in Proposition~\ref{prop:local} lie arbitrarily
close to the saddle level $h=L$. To obtain further zeros, we first
choose intervals of sign change away from this level at
$\lambda=\lambda_*$. We shall then take the variations of the
parameters in Proposition~\ref{prop:local} sufficiently small to
preserve these intervals.

Since $G_0^*=G_2^*=0$, Proposition~\ref{prop:trace} implies that
$M_2^{\ann{0}}(h;\lambda_*)$ and $M_2^{\ann{\infty}}(h;\lambda_*)$
coincide on $(L^*,0)$. Moreover, by~\eqref{eq:rank} and~\eqref{eq:shared},
\[
 D^*(s)=s^m\bigl(\beta_m^*\log|s|+O(1)\bigr).
\]
We choose the intervals of sign change as follows.
\begin{itemize}
\item On $(L^*,0)$, both functions are negative near $L^*$ since
$\beta_m^*>0$. On the other hand, by~\eqref{eq:center}, they are
positive near $0$ since $q_1^*<0$ and $h<0$. Thus we obtain one
interval of sign change on each of $\ann{0}$ and $\ann{\infty}$.
\item On $(R^*,L^*)$, the Melnikov function on $\ann{7}$ is equal
to $2D^*(s)$, where $s<0$. Hence its sign near $L^*$ is $(-1)^{m+1}$,
which is opposite to its sign at $h_*$. This gives one interval
of sign change on $\ann{7}$.
\item The exterior oval is regular at $h=0$. By~\eqref{eq:trace}
and~\eqref{eq:center}, we have
\[
 M_2^{\ann{\infty}}(0;\lambda_*)=0,\qquad
 \left.\frac{d}{dh}M_2^{\ann{\infty}}(h;\lambda_*)\right|_{h=0}
 =q_1^*<0.
\]
Thus the exterior function changes sign at $h=0$ and is negative
for $h>0$ sufficiently small. Since $G_0^*=0$ and $G_1^*>0$,
it follows from~\eqref{eq:outer} that
\[
 M_2^{\ann{\infty}}(h;\lambda_*)=2\pi G_1^*\sqrt h+O(1)
 \qquad\text{as }h\to+\infty.
\]
It is therefore positive at some sufficiently large fixed energy
$h_+$. This gives two more intervals of sign change on
$\ann{\infty}$, one containing $0$ and the other contained in
$(0,h_+]$.
\end{itemize}

Choose the above intervals to be disjoint on each annulus, and take
$\delta>0$ so small that they lie outside $|s|\leq\delta$.
We now apply Proposition~\ref{prop:local} with $G_0<0$. For all three
choices of parameters sufficiently close to $\lambda_*$, the fixed
intervals remain outside $|s|<\delta$ and the signs at their endpoints
are preserved. In particular, $M_2^{\ann{\infty}}(h_+)>0$.
However, by~\eqref{eq:outer},
\[
 \lim_{h\to+\infty}\frac{M_2^{\ann{\infty}}(h)}{2\pi h}=G_0<0.
\]
Hence we obtain one further sign change on $\ann{\infty}$ for $h>h_+$.
Altogether we have obtained at least $(1,4,1)$ additional sign-changing
zeros. Adding these numbers to the three triples in~\eqref{eq:localcounts}
gives the triples in~\eqref{eq:global}.

It remains to obtain one limit cycle from each of $\ann{3}$ and
$\ann{4}$. Since $\mathcal D^*\ne0$, the three choices of parameters
can be made to differ only in $d_0,d_1$. Hence the Hamiltonian $H$
and the functions $Z$ and $\mu$ corresponding to $\xi=\xi_3$ are
the same in all three cases.

By the factorization
$V'(x)=(1-\alpha_2^2)(x-\xi_1)(x-\xi_2)(x-\xi_3)$, we have
\[
 V'''(\xi_3)=2(1-\alpha_2^2)(2\xi_3-\xi_1-\xi_2)>0.
\]
It follows from Proposition~\ref{prop:offaxis} that
\[
 \mu(e_3)=\xi_3,\qquad
 \mu'(e_3)=-\frac{V'''(\xi_3)}{4(V''(\xi_3))^2}<0.
\]
Thus we can choose $h_0\in(e_3,e_2)$ sufficiently close to $e_3$
so that $\mu'(h_0)<0$ and $\xi_2<\mu(h_0)<\xi_3$. Put $c=\mu(h_0)$.
Then $V'(c)\ne0$, as required in~\eqref{eq:A}. Since
$M_1^{\ann{3}}(h)=2Z(h)(\mu(h)-c)$, we obtain
\[
 M_1^{\ann{3}}(h_0)=0,\qquad
 (M_1^{\ann{3}})'(h_0)=2Z(h_0)\mu'(h_0)\ne0.
\]
By~\eqref{eq:offdirect}, $h_0$ is also a simple zero of
$M_1^{\ann{4}}$. By Proposition~\ref{prop:melnikov}, this choice
of $c$ leaves the three second Melnikov functions unchanged.
Applying Lemma~\ref{lem:persistence} to the above intervals of sign
change and to the two simple zeros, we obtain at least
$(5m-3)+(1+4+1)+2=5m+5$ limit cycles for all sufficiently small
nonzero $\varepsilon$.
\end{proof}

\subsection{Proof of \texorpdfstring{Theorem~\ref{thm:main}}{Theorem 1.1}}\label{sec:counts}
\begin{proof}
We apply Corollary~\ref{cor:global} with $m=4$. We first find a
zero of the map $\Phi_4$ in~\eqref{eq:Phi} and verify the conditions
on the coefficients. We then determine the sign of $M_2^{\ann{7}}$
at one regular level.

Fix $b=3$ and $g_2=1$. Then $R=-45/4<-1<L=-7/12$, so we may take
$h_*=-1$. The nine remaining components of $\lambda$ are
\[
 \mathbf z=(\alpha_0,\alpha_1,\alpha_2,d_0,d_1,d_2,d_3,g_0,g_1).
\]
For fixed $\alpha_0,\alpha_1,\alpha_2$, the nine equations
$\Phi_4(\mathbf z)=0$ are affine in the other six variables.
Table~\ref{tab:s3point} gives an approximate solution
$\bar{\mathbf z}$ rounded to eight decimal places.
\par\smallskip\noindent\begin{minipage}{\linewidth}\centering\setlength{\abovecaptionskip}{2pt}
\captionof{table}{Approximate coordinates of $\bar{\mathbf z}$.}\label{tab:s3point}
\smallskip
\begin{tabular}{@{}cr@{\qquad}cr@{\qquad}cr@{}}\toprule
 $\alpha_0$ & $20.04086263$ & $d_0$ & $2.08339448$ & $d_3$ & $0.16268851$\\
 $\alpha_1$ & $-3.03078629$ & $d_1$ & $-0.27551250$ & $g_0$ & $-41.75302260$\\
 $\alpha_2$ & $0.92099261$ & $d_2$ & $-0.16268851$ & $g_1$ & $11.94005990$\\\bottomrule
\end{tabular}
\end{minipage}\par\smallskip
Let $\mathcal B$ be the closed ball of radius $10^{-37}$ about
$\bar{\mathbf z}$ in the maximum norm. The full coordinates used for
$\bar{\mathbf z}$ and the verification programs are given in the
supplementary material. By interval arithmetic~\cite{johansson2017},
throughout $\mathcal B$ we have $0<\alpha_2<1$ and
$\alpha_1^2<4\alpha_0\alpha_2$, so that $C(x)>0$ for all $x\in\R$.
The three zeros of $V'(x)$ lie in $(-23,-22)$, $(1,2)$ and $(6,7)$,
respectively, and
\[
 -5958<e_1<-5957,\qquad -186<e_3<-185,\qquad -82<e_2<-81.
\]
Hence the ordering~\eqref{eq:order} holds.

To verify~\eqref{eq:rank}, let $J(\mathbf z)=D_{\mathbf z}\Phi_4(\mathbf z)$
and let $\mathsf A$ be the midpoint matrix of an interval enclosure
of $J(\bar{\mathbf z})^{-1}$. We obtain
\[
 \|\mathsf A\Phi_4(\bar{\mathbf z})\|_\infty<10^{-53},\qquad
 \sup_{\mathbf z\in\mathcal B}\|I-\mathsf A J(\mathbf z)\|_\infty<10^{-24}.
\]
By the contraction criterion~\cite{moore2009}, these bounds imply
that $\Phi_4$ has a unique zero $\mathbf z^*$ in $\mathcal B$.
Since the second bound also implies that $J(\mathbf z^*)$ is
nonsingular, we have $\operatorname{rank}D_\lambda\Phi_4(\lambda_*)=9$
at the corresponding parameter value $\lambda_*$. Moreover,
throughout $\mathcal B$ we have
\[
 \begin{gathered}
 3.49<10^{11}\beta_4<3.50,\qquad -1.34<10^{10}q_1<-1.33,\\
 1.16<G_1<1.17,\qquad 2882<\mathcal D<2883.
 \end{gathered}
\]

It remains to verify that $M_2^{\ann{7}}(-1)>0$.
By~\eqref{eq:periods} and~\eqref{eq:weighted}, it suffices to integrate
$f$ over one period of the regular oval $\Gamma_{-1}^{\ann{7}}$.
Using $dt=(\partial_x H\,dy-\partial_y H\,dx)/|\nabla H|^2$
and the validated integration method of Br\'ehard et al.%
~\cite[Sections~4 and~5]{bbjt2024}, we obtain, uniformly on $\mathcal B$,
\[
 1.10<10^{10}M_2^{\ann{7}}(-1)<1.11.
\]
Thus all the hypotheses of Corollary~\ref{cor:global} hold.
Taking $m=4$ in~\eqref{eq:global} and adding one limit cycle from
each of $\ann{3}$ and $\ann{4}$, we obtain Table~\ref{tab:counts}.
Since $\mathcal D^*\ne0$, the three systems can be chosen to differ
only in $d_0,d_1$.
\par\smallskip\noindent\begin{minipage}{\linewidth}\centering\setlength{\abovecaptionskip}{2pt}
\captionof{table}{The twenty-five selected limit cycles in each configuration.}
\label{tab:counts}\smallskip
\begin{tabular}{@{}ccccccc@{}}\toprule
 & $\ann{0}$ & $\ann{\infty}$ & $\ann{7}$ & $\ann{3}$ & $\ann{4}$ & Total\\\midrule
 (a) & 8&11&4&1&1&25\\
 (b) & 7&11&5&1&1&25\\
 (c) & 8&10&5&1&1&25\\\bottomrule
\end{tabular}
\end{minipage}\par\smallskip
Finally, we determine the relative positions of the selected limit
cycles. By Figure~\ref{fig:phase} and Table~\ref{tab:annuli}, the
ovals of $\ann{0}$ and $\ann{7}$ are mutually exterior, and each
exterior oval surrounds both families. In turn, each oval of
$\ann{7}$ surrounds the two mutually exterior ovals selected in
$\ann{3}$ and $\ann{4}$. These inclusions persist for
$0<|\varepsilon|\ll1$, since the annular neighborhoods of the selected
ovals can be taken with disjoint closures. Denoting the numbers of selected limit cycles from
$\ann{0},\ann{\infty},\ann{7}$ by $n_0,n_\infty,n_7$, respectively,
we obtain the configuration
\[
 C^{n_\infty}\supset\bigl[C^{n_0}+(C^{n_7}\supset 2C)\bigr].
\]
The three rows of Table~\ref{tab:counts} now give~\eqref{eq:configurations}.
\end{proof}

\clearpage
\phantomsection

\end{document}